\documentclass[11pt,reqno]{amsart}

\usepackage[a4paper,left=25mm,right=25mm,top=24mm,bottom=24mm]{geometry}
\usepackage{amsmath,amssymb,mathtools,amsthm,mathrsfs}
\usepackage{enumitem,microtype}
\usepackage[hidelinks]{hyperref}
\numberwithin{equation}{section}
\newtheorem{theorem}{Theorem}[section]
\newtheorem{proposition}[theorem]{Proposition}
\newtheorem{lemma}[theorem]{Lemma}
\newtheorem{corollary}[theorem]{Corollary}
\theoremstyle{remark}
\newtheorem{remark}[theorem]{Remark}
\newcommand{\D}{\mathbb D}
\newcommand{\T}{\mathbb T}
\newcommand{\C}{\mathbb C}
\newcommand{\norm}[1]{\left\lVert #1\right\rVert}
\newcommand{\Dmass}{\mathcal M}
\allowdisplaybreaks[1]
\title[Joint Nevanlinna Counting and Essential Norms]{Joint Nevanlinna Counting and Essential Norms for Differences of Composition Operators on Hardy Spaces}

\author{Songxiao Li}
\address{Department of Mathematics, Shantou University, Guangdong 515063, China}
\email{jyulsx@163.com}

\author{Yecheng Shi}
\address{School of Mathematics and Statistics, Lingnan Normal University, Zhanjiang 524048, Guangdong, China}
\email{09ycshi@sina.cn}


\begin{document}
\begin{abstract}
In this paper, we study the essential norm of differences of
composition operators on Hardy spaces and prove that for
$2\le p<\infty$,
\[
 \norm{C_\varphi-C_\psi}_{e,H^p}^p
 \asymp_p
 \limsup_{|a|\to1^-}\frac{1}{1-|a|^2}
 \int_\C |w|^{p-2}
 N_{\sigma_a\circ\varphi-\sigma_a\circ\psi}(w)\,dA(w),
\]
where $\sigma_a(z)=(a-z)/(1-\overline az)$ and $N_F$ is the
Nevanlinna counting function of $F$.
For $1<p<2$, we show that the upper estimate cannot hold
with a constant depending only on $p$, although the vanishing
of the above limsup still characterizes compactness on $H^p$.
For $0<p\le1$, this condition is sufficient but not necessary
for compactness.
We also characterize the compactness of $C_\varphi-C_\psi$
on $H^p$ for all $0<p<\infty$ in terms of local averages of
Nevanlinna counting functions weighted by $\rho^q$ at the
preimages, where $q>0$ and $\rho(z)$ is the pseudohyperbolic
distance between $\varphi(z)$ and $\psi(z)$.
Finally, we give a negative answer to a question raised
in our 2018 paper.
\end{abstract}
\hypersetup{
  pdftitle={Joint Nevanlinna Counting and Essential Norms for Differences of Composition Operators on Hardy Spaces},
  pdfauthor={Songxiao Li and Yecheng Shi}
}
\maketitle
\enlargethispage{3pt}

\section{Introduction}
\label{sec:intro}

Let $\D$ be the open unit disk in the complex plane $\C$ and
$\T$ its boundary. We denote by $dA$ and $dm$ the normalized
area measure on $\C$ and the normalized arc length measure
on $\T$, respectively, and write $A(E)=\int_E dA$ for a
Borel set $E\subset\D$. For $0<p<\infty$, the Hardy space
$H^p$ consists of all analytic functions $f$ on $\D$ such that
\[
 \norm{f}_{H^p}^p
 =\sup_{0<r<1}\int_\T|f(r\zeta)|^p\,dm(\zeta)<\infty.
\]
As usual, we identify $f\in H^p$ with its radial boundary
function $f^*$ on $\T$ and have
$\norm{f}_{H^p}=\norm{f^*}_{L^p(m)}$.
Given an analytic self-map $\varphi$ of $\D$, the composition
operator $C_\varphi$ is defined by $C_\varphi f=f\circ\varphi$.
By Littlewood's subordination principle, $C_\varphi$ is
bounded on $H^p$ for all $0<p<\infty$ \cite{Shapiro1993}.

Throughout the paper, $\varphi$ and $\psi$ are analytic
self-maps of $\D$ and $T=C_\varphi-C_\psi$.
For $a\in\D$, let $\sigma_a(z)=(a-z)/(1-\overline az)$
be the automorphism of $\D$ interchanging $0$ and $a$.
We denote by $d(z,w)=|\sigma_w(z)|$ the pseudohyperbolic
distance on $\D$ and by
$\Delta(a,r)=\{z\in\D:d(z,a)<r\}$ the pseudohyperbolic
disk with center $a$ and radius $r\in(0,1)$.
We set $\rho(z)=d(\varphi(z),\psi(z))$ and denote the radial
boundary values of $\varphi$, $\psi$ and $\rho$ by
$\varphi^*$, $\psi^*$ and $\rho^*$, respectively.

For a nonconstant analytic $F:\D\to\C$, write
$N_F(w)=\sum_{F(z)=w}\log(1/|z|)$ for its Nevanlinna counting
function on $\C\setminus\{F(0)\}$, with preimages counted with
multiplicity. We set $N_F\equiv0$ for constant $F$ and take the
values at excluded points to be zero in area integrals. For $q>0$ and
$w\in\D\setminus\{\varphi(0),\psi(0)\}$, define the paired
counting function
\begin{equation}
 \mathcal F_q^{\varphi,\psi}(w)
 =\sum_{\varphi(z)=w}\rho(z)^q\log\frac1{|z|}
 +\sum_{\psi(z)=w}\rho(z)^q\log\frac1{|z|}.
 \label{eq:paired-counting-definition}
\end{equation}

For $1\le p<\infty$, we denote by $\norm{S}_{e,H^p}$
the essential norm of a bounded operator $S$ on $H^p$.
Shapiro \cite[Theorem~2.3]{Shapiro1987} proved that
\[
 \norm{C_\varphi}_{e,H^2}^2
 =\limsup_{|w|\to1^-}\frac{N_\varphi(w)}{\log(1/|w|)}.
\]
Luo and Li \cite{LuoLi2011} obtained essential norm estimates
in terms of $N_\varphi$ on Hardy spaces.
Shapiro and Sundberg \cite[Section~5.3]{ShapiroSundberg1990}
asked how to characterize compactness of $C_\varphi-C_\psi$
on $H^2$ and suggested the use of a joint Nevanlinna counting
function. J.~E.~Shapiro \cite[Theorem~4.5]{Shapiro1998} used
the singular parts of the Aleksandrov measures to bound
$\norm{C_\varphi-C_\psi}_{e,H^2}$ from below.

For $1<p<\infty$, Saukko \cite[Theorem~C]{Saukko2011} showed
that $C_\varphi-C_\psi$ is compact on $H^p$ if both weighted
composition operators $f\mapsto\rho^*(f\circ\varphi)^*$ and
$f\mapsto\rho^*(f\circ\psi)^*$ are compact from $H^p$ into
$L^p(m)$, where $\rho^*$ denotes the radial boundary function
of $\rho$. A characterization of compact differences on $H^2$
was obtained by Choe, Choi, Koo, and Yang
\cite[Theorem~1.2]{ChoeChoiKooYang2020} in terms of
Bergman--Carleson measures involving the derivatives of
$\varphi$ and $\psi$. A characterization without derivatives,
including the reproducing kernel thesis for compactness,
was subsequently given in
\cite[Theorem~1.1]{ChoeChoiKooPark2022}.
By a result of Nieminen and Saksman
\cite{NieminenSaksman2004}, compactness of $C_\varphi-C_\psi$
on $H^p$ is independent of $p$ for $1\le p<\infty$.
This result was extended to the full range $0<p<\infty$
and to finite linear combinations of composition operators
by Doubtsov and Rutsky
\cite[Theorem~1.1]{DoubtsovRutsky2025}.

In \cite[Theorem~1.2]{ChoeChoiKooPark2022}, two-sided estimates
for the essential norm of $C_\varphi-C_\psi$ on $H^2$ were
obtained in terms of normalized kernel functions, with
comparison constants allowed to depend on the inducing maps.
Our first result gives two-sided essential norm estimates
in terms of the Nevanlinna counting function of
$\sigma_a\circ\varphi-\sigma_a\circ\psi$, with constants
depending only on $p$.

Throughout the paper, for nonnegative quantities $X$ and $Y$,
we write $X\lesssim Y$ if $X\le CY$ for some absolute
constant $C>0$, and $X\asymp Y$ if $X\lesssim Y$ and
$Y\lesssim X$. A subscript indicates the parameters on
which the constant may depend.

\begin{theorem}
\label{thm:uniform-essential}
Let $2\le p<\infty$. For all analytic self-maps $\varphi,\psi$ of $\D$,
\begin{equation}
 \norm{C_\varphi-C_\psi}_{e,H^p}^p
 \asymp_p
 \limsup_{|a|\to1^-}\frac{1}{1-|a|^2}
 \int_\C |w|^{p-2}
 N_{\sigma_a\circ\varphi-\sigma_a\circ\psi}(w)\,dA(w).
 \label{eq:uniform-essential}
\end{equation}
When $p=2$, the lower estimate holds with the optimal constant $2$:
\[
 \norm{C_\varphi-C_\psi}_{e,H^2}^2\ge
 2\limsup_{|a|\to1^-}\frac{1}{1-|a|^2}
 \int_\C N_{\sigma_a\circ\varphi-\sigma_a\circ\psi}(w)\,dA(w).
\]
\end{theorem}

The range $p\ge2$ in the uniform upper estimate is sharp.

\begin{theorem}
\label{thm:sub-Hilbert-failure}
Let $1<p<2$. There is no constant $C_p>0$ such that, for all
analytic self-maps $\varphi,\psi$ of $\D$,
\[
 \norm{C_\varphi-C_\psi}_{e,H^p}^p
 \le C_p\limsup_{|a|\to1^-}\frac{1}{1-|a|^2}
 \int_\C |w|^{p-2}
 N_{\sigma_a\circ\varphi-\sigma_a\circ\psi}(w)\,dA(w).
\]
\end{theorem}

For $a\in\D$ and $t>1/p$, let
$k_{a,p,t}(z)=(1-|a|^2)^{t-1/p}(1-\overline az)^{-t}$.
By Proposition~\ref{prop:uniform-kernel-lambda} and
\eqref{eq:exact-mobius-limsup}, Theorem~\ref{thm:uniform-essential}
is equivalent to
\[
 \norm{T}_{e,H^p}^p\asymp_{p,t}
 \limsup_{|a|\to1^-}\norm{Tk_{a,p,t}}_{H^p}^p,
 \qquad 2\le p<\infty.
\]
Taking $t=2/p$ gives the kernel comparison proposed in
\cite[Remark~3.1]{ShiLi2018}, with constants depending only on $p$.
By Proposition~\ref{prop:uniform-kernel-lambda} and
\eqref{eq:exact-mobius-limsup}, Theorem~\ref{thm:sub-Hilbert-failure}
rules out the upper estimate with a constant depending only on $p,t$
for $1<p<2$ and every fixed $t>1/p$.

For $p>2$, we obtain the upper bound by applying a Poisson variation
inequality along dyadic chains to the difference embedding for the
measure induced by $(\varphi^*,\psi^*)$. In
Section~\ref{sec:sub-Hilbert}, we construct symbols with $N$ boundary
contacts for which the ratio of the $p$th power of the essential
norm to the counting limsup grows at least as $N^{1-p/2}$.

\begin{theorem}
\label{thm:intro-compactness}
Let $0<p<\infty$ and let $\varphi,\psi$ be analytic self-maps
of $\D$. The following conditions are equivalent:
\begin{enumerate}[label=\textup{(\roman*)},itemsep=2pt,topsep=3pt]
\item $C_\varphi-C_\psi$ is compact on $H^p$;
\item the unweighted counting integral satisfies
\[
 \lim_{|a|\to1^-}\frac{1}{1-|a|^2}
 \int_\C N_{\sigma_a\circ\varphi-\sigma_a\circ\psi}(w)
 \,dA(w)=0;
\]
\item for some $q>0$ and $0<r<1$ (equivalently, for every such $q,r$),
\[
 \frac1{A(\Delta(a,r))}\int_{\Delta(a,r)}
 \frac{\mathcal F_q^{\varphi,\psi}(w)}{\log(1/|w|)}\,dA(w)
 \longrightarrow0\qquad(|a|\to1^-).
\]
\end{enumerate}
\end{theorem}

At $p=2$, part~\textup{(ii)} expresses the normalized kernel
criterion of \cite[Theorem~1.1]{ChoeChoiKooPark2022} through the
counting function of $\sigma_a\circ\varphi-\sigma_a\circ\psi$
by \eqref{eq:exact-mobius-limsup}. By independence of compactness
from the Hardy exponent, the same condition characterizes compactness
on every $H^p$. Gallardo-Guti\'errez, Nieminen, and Saksman
\cite[Theorem~1.1\textup{(c)}]{GNS2026} gave
part~\textup{(iii)} for $p=q=2$ with the equivalent normalization
$(1-|a|^2)^{-3}$ on the integral over $\Delta(a,r)$. In
Section~\ref{sec:averaged-counting}, we use H\"older's inequality
to pass from $q=2$ to all $q>0$. Their Theorem~1.1\textup{(d)}
and Corollary~1.2 also give the criterion in terms of the sum of
the two measures weighted by $\rho^2$ on $H^2$, which we record
for every $H^p$ in Corollary~\ref{cor:omega-only}.

Shi and Li \cite[Remark~3.3]{ShiLi2018} asked whether compactness of $C_\varphi-C_\psi$ is equivalent to
\[
 \rho(w)\bigl(N_\varphi(w)+N_\psi(w)\bigr)
 =o\bigl(\log(1/|w|)\bigr)
 \qquad(|w|\to1^-).
\]
For the pair $(\varphi_1,\psi_1)$ of Proposition~\ref{poly:target-condition},
$C_{\varphi_1}-C_{\psi_1}$ is compact on every $H^p$,
although the ratio in \eqref{poly:target-test}
tends to $1$ along $w=-r$ as $r\to1^-$.
For the pair $(\varphi_2,\psi_2)$, the ratio tends to zero as $|w|\to1^-$, whereas the difference $C_{\varphi_2}-C_{\psi_2}$ is noncompact on every $H^p$.

Section~\ref{sec:prelim} contains some preliminary results
on Nevanlinna counting functions and kernel estimates.
In Section~\ref{sec:consequences}, we establish the M\"obius
counting criteria and essential norm lower bounds.
The proofs of Theorems~\ref{thm:uniform-essential}
and~\ref{thm:sub-Hilbert-failure} are given in
Sections~\ref{sec:Hilbert} and~\ref{sec:sub-Hilbert},
respectively. Section~\ref{sec:averaged-counting} completes
the proof of Theorem~\ref{thm:intro-compactness}.
The polynomial counterexamples are given in
Section~\ref{sec:examples}.

\section{Counting identities and uniform kernel estimates}
\label{sec:prelim}

For $0<p<\infty$ and $F\in H^p$, set
\begin{equation}
 \mathcal N_p(F)=\int_\C |w|^{p-2}N_F(w)\,dA(w).
 \label{eq:N-p-definition}
\end{equation}
The Hardy--Stein identity and the area formula give

\begin{lemma}
\label{lem:HSN}
For $0<p<\infty$ and $F\in H^p$,
\begin{equation}
 \norm{F}_{H^p}^p
 =|F(0)|^p+\frac{p^2}{2}\mathcal N_p(F).
 \label{eq:HSN}
\end{equation}
In particular, $\mathcal N_p(cF)=|c|^p\mathcal N_p(F)$ for $c\in\C$.
\end{lemma}

\begin{proof}
The case of constant $F$ is clear. For nonconstant $F$ and
$0<r<1$, put
\[
 N_F(r,w)=\sum_{\substack{F(z)=w\\ |z|<r}}\log\frac r{|z|},
 \qquad w\in\C\setminus\{F(0)\}.
\]
By \cite[(2.9)]{EssenSheaStanton1985},
\begin{equation}
 \int_\T |F(r\zeta)|^p\,dm(\zeta)
 =|F(0)|^p+\frac{p^2}{2}
  \int_\C |w|^{p-2}N_F(r,w)\,dA(w).
 \label{eq:HSN-r}
\end{equation}
Since $N_F(r,w)$ increases to $N_F(w)$ as $r\to1^-$
for $w\ne F(0)$, the monotone convergence theorem applied
to \eqref{eq:HSN-r} gives \eqref{eq:HSN}.
The last assertion follows directly from \eqref{eq:HSN}.
\end{proof}

For $0<p<\infty$, $t>1/p$, and $a\in\D$, define
\begin{equation*}
 k_{a,p,t}(z)=\frac{(1-|a|^2)^{t-1/p}}{(1-\overline a z)^t},\qquad
 \widetilde k_{a,p,t}(z)=\frac{(1-|a|)^{t-1/p}}{(1-\overline a z)^t}.
\end{equation*}
Here and below, powers of numbers in the right half-plane are
formed using the principal logarithm. Put
\begin{equation}
 F_{a,t}^{\varphi,\psi}(z)
 =\frac{1}{(1-\overline a\varphi(z))^t}
  -\frac{1}{(1-\overline a\psi(z))^t},
 \qquad z\in\D,
 \label{eq:F-a-t-definition}
\end{equation}
so that $Tk_{a,p,t}=(1-|a|^2)^{t-1/p}F_{a,t}^{\varphi,\psi}$.
Since $pt>1$, the standard estimate
\[
 \int_\T |1-\overline a\zeta|^{-pt}\,dm(\zeta)
 \asymp_{p,t}(1-|a|^2)^{1-pt}
\]
gives $\norm{k_{a,p,t}}_{H^p}\asymp_{p,t}1$. Also, $k_{a,p,t}\to0$
uniformly on compact subsets of $\D$ as $|a|\to1^-$. Set
$B_{p,t}=\sup_{a\in\D}\norm{k_{a,p,t}}_{H^p}<\infty$.
The two normalizations satisfy
\begin{equation}
 k_{a,p,t}=(1+|a|)^{t-1/p}\widetilde k_{a,p,t}.
 \label{eq:normalizations}
\end{equation}
Consequently,
\[
 \limsup_{|a|\to1^-}\norm{Tk_{a,p,t}}_{H^p}^p
 =2^{pt-1}
 \limsup_{|a|\to1^-}
 \norm{T\widetilde k_{a,p,t}}_{H^p}^p.
\]

Applying Lemma~\ref{lem:HSN} to $Tk_{a,p,t}$ gives

\begin{lemma}
\label{lem:exact-general}
Let $0<p<\infty$, $t>1/p$, and $T=C_\varphi-C_\psi$. For every
$a\in\D$,
\begin{equation}
 \norm{Tk_{a,p,t}}_{H^p}^p
 =|(Tk_{a,p,t})(0)|^p+
 \frac{p^2}{2}(1-|a|^2)^{pt-1}
 \mathcal N_p(F_{a,t}^{\varphi,\psi}).
 \label{eq:exact-general}
\end{equation}
Moreover,
\begin{equation}
 \limsup_{|a|\to1^-}\norm{Tk_{a,p,t}}_{H^p}^p
 =\frac{p^2}{2}\limsup_{|a|\to1^-}
      (1-|a|^2)^{pt-1}\mathcal N_p(F_{a,t}^{\varphi,\psi}).
 \label{eq:limsup-general}
\end{equation}
\end{lemma}

\begin{proof}
Since $Tk_{a,p,t}=(1-|a|^2)^{t-1/p}F_{a,t}^{\varphi,\psi}$,
Lemma~\ref{lem:HSN} and the scaling identity for $\mathcal N_p$
give \eqref{eq:exact-general}. As $t>1/p$ and
$\varphi(0),\psi(0)\in\D$, the compact convergence of $k_{a,p,t}$
implies
$(Tk_{a,p,t})(0)=k_{a,p,t}(\varphi(0))-k_{a,p,t}(\psi(0))\to0$
as $|a|\to1^-$. Taking limsups in \eqref{eq:exact-general}
gives \eqref{eq:limsup-general}.
\end{proof}

For $s\ge0$ and $a\in\D$, put
$Q_s(a)=\{z\in\overline\D:|z-a|<2^{s+1}(1-|a|)\}$.
For $0<p<\infty$, define
\begin{equation}
 \begin{aligned}
 \lambda_{p,s}^{\varphi,\psi}(a)
 ={}&\int_\T \mathbf1_{Q_s(a)}(\varphi^*)
 \left|\frac{\varphi^*-\psi^*}{1-\overline a\psi^*}\right|^p\,dm+\int_\T \mathbf1_{Q_s(a)}(\psi^*)
 \left|\frac{\varphi^*-\psi^*}{1-\overline a\varphi^*}\right|^p\,dm.
 \end{aligned}
 \label{eq:B-symbol-lambda}
\end{equation}

\begin{proposition}
\label{prop:kernel-criterion}
Let $0<p<\infty$ and $t>1/p$. Then $C_\varphi-C_\psi$ is compact
on $H^p$ if and only if
\[
 \norm{(C_\varphi-C_\psi)k_{a,p,t}}_{H^p}\longrightarrow0
 \qquad (|a|\to1^-).
\]
The condition holds for some $t>1/p$ if and only if it holds for every $t>1/p$.
\end{proposition}

\begin{proof}
Fix $s\ge0$. By \cite[Theorem~3.1]{ChoeChoiKooPark2022},
\[
 \norm{T\widetilde k_{a,p,t}}_{H^p}\to0
 \quad\Longleftrightarrow\quad
 \frac{\lambda_{p,s}^{\varphi,\psi}(a)}{1-|a|}\to0
 \qquad (|a|\to1^-).
\]
The latter condition is equivalent to compactness of $T$ on $H^p$
for $0<p<\infty$ by
\cite[Corollary~4.1]{DoubtsovRutsky2025}. Equation~\eqref{eq:normalizations}
gives the criterion with $k_{a,p,t}$ for every $t>1/p$.
\end{proof}

Choe, Choi, Koo, and Park \cite[(3.19)]{ChoeChoiKooPark2022}
bounded $\lambda_{p,s}^{\varphi,\psi}(a)/(1-|a|)$ by two kernel
tests at $a$ and an auxiliary point, with a constant depending
only on $p,s,t$. Their reverse estimate
\cite[Corollary~3.7]{ChoeChoiKooPark2022} contains the factor
$1+\norm{m_\varphi}_s+\norm{m_\psi}_s$, where
$m_\chi=m\circ(\chi^*)^{-1}$ and
$\norm{m_\chi}_s=\sup_{a\in\D}m_\chi(Q_s(a))/(1-|a|)$.
We obtain a constant depending only on $p,s,t$ by keeping
$|\varphi^*-\psi^*|$ in the estimates on $Q_j(a)\setminus Q_{j-1}(a)$.
The following inequality gives the required pointwise bound.

\begin{lemma}
\label{lem:power}
For each $t>0$, there is a constant $M_t>0$ such that
$|u^t-v^t|\le M_t|u-v|\,|v|^{t-1}$ whenever $\operatorname{Re}u,\operatorname{Re}v>0$ and $|u|\le2|v|$.
\end{lemma}

\begin{proof}
Use the principal logarithm for the powers. The arguments of
$u$ and $v$ lie in $(-\pi/2,\pi/2)$, so their difference lies
in $(-\pi,\pi)$. For $\xi=u/v$ this gives
$\log \xi=\log u-\log v$ and
$u^t-v^t=v^t(\xi^t-1)$. If $|\xi-1|\le1/2$, then
$1/2\le|1+s(\xi-1)|\le3/2$ for $0\le s\le1$. Hence
\[
 \xi^t-1
 =t(\xi-1)\int_0^1(1+s(\xi-1))^{t-1}\,ds,
\]
so $|1-\xi^t|\le t\,2^{|t-1|}|1-\xi|$.
If $|\xi-1|>1/2$, then $|1-\xi^t|\le1+2^t\le2(1+2^t)|1-\xi|$.
Thus we may take $M_t=\max\{t\,2^{|t-1|},2(1+2^t)\}$.
\end{proof}

\begin{proposition}
\label{prop:uniform-kernel-lambda}
Let $0<p<\infty$, $s\ge0$, and $t>1/p$. Then, for all analytic
self-maps $\varphi,\psi$ of $\D$,
\[
 \limsup_{|a|\to1^-}
 \norm{(C_\varphi-C_\psi)k_{a,p,t}}_{H^p}^p
 \asymp_{p,s,t}
 \limsup_{|a|\to1^-}
 \frac{\lambda_{p,s}^{\varphi,\psi}(a)}{1-|a|}.
\]
\end{proposition}

\begin{proof}
Write $\lambda_{p,s}=\lambda_{p,s}^{\varphi,\psi}$ and use
$\widetilde k_{a,p,t}$ in place of $k_{a,p,t}$, by \eqref{eq:normalizations}.

To bound the local integral limsup by the kernel limsup, we use
the estimate of Choe, Choi, Koo, and Park
\cite[(3.19)]{ChoeChoiKooPark2022} at two centers.
There are constants $N=N(s,t)>0$ and $C=C(p,s,t)>0$ such that,
with $a_N=ae^{-iN(1-|a|)}$,
\[
 \frac{\lambda_{p,s}(a)}{1-|a|}
 \le C\left(
 \norm{T\widetilde k_{a,p,t}}_{H^p}^p
 +
 \norm{T\widetilde k_{a_N,p,t}}_{H^p}^p
 \right)
\]
whenever $|a|$ is close enough to $1$. Since $|a_N|=|a|$, we obtain
\[
 \limsup_{|a|\to1^-}
 \frac{\lambda_{p,s}(a)}{1-|a|}
 \lesssim_{p,s,t}
 \limsup_{|a|\to1^-}
 \norm{T\widetilde k_{a,p,t}}_{H^p}^p.
\]

For the kernel upper bound, split the boundary integral by the
relative sizes of the two denominators. Let $h=1-|a|$ and
$\alpha=pt-1>0$. For almost every $\zeta\in\T$, put
$A_a=1-\overline a\varphi^*(\zeta)$ and
$B_a=1-\overline a\psi^*(\zeta)$. Define
\[
 \Gamma_1(a)=\{\zeta\in\T:|A_a|\le2|B_a|\},
 \qquad
 \Gamma_2(a)=\{\zeta\in\T:|B_a|\le2|A_a|\}.
\]
Since $|A_a|,|B_a|\ge h$, their union has full measure in $\T$.
On $\Gamma_1(a)$ we have
$A_a^{-t}-B_a^{-t}=A_a^{-t}(1-(A_a/B_a)^t)$,
and on $\Gamma_2(a)$ we interchange $A_a$ and $B_a$.
The quotients use the principal logarithm, as in Lemma~\ref{lem:power}.
Set
\[
 I_1(a)=\int_{\Gamma_1(a)}|A_a|^{-pt}|1-(A_a/B_a)^t|^p\,dm,
 \qquad
 I_2(a)=\int_{\Gamma_2(a)}|B_a|^{-pt}|1-(B_a/A_a)^t|^p\,dm.
\]
Therefore
\[
\begin{aligned}
\norm{T\widetilde k_{a,p,t}}_{H^p}^p
&=h^\alpha
  \int_\T |A_a^{-t}-B_a^{-t}|^p\,dm\le h^\alpha\bigl(I_1(a)+I_2(a)\bigr).
\end{aligned}
\]

For the estimate of $I_1(a)$, we first place each window $Q_j(a)$
inside a window of aperture $s$. Put $j_0=\lceil s\rceil+2$ and,
for $h$ sufficiently small, choose $N_a\ge j_0$ such that
\[
 2^{N_a-s+1}h<1\le2^{N_a-s+2}h.
\]
Thus $2^{N_a-s+1}h\in[1/2,1)$. For $j_0\le j\le N_a$,
set $L_j=2^{j-s+1}$ and $b_j=(1-L_jh)a/|a|$.
The choice of $N_a$ ensures that
$0<L_jh<1$, so $b_j\in\D$ and
$1-|b_j|=L_jh$.
Moreover, $Q_j(a)\subset Q_s(b_j)$. Indeed,
$|a-b_j|=(L_j-1)h$, and for $z\in Q_j(a)$,
\[
 \begin{aligned}
 |z-b_j|
 < (2^{j+1}+L_j-1)h<2^{j+2}h
 =2^{s+1}(1-|b_j|).
 \end{aligned}
\]
The last inequality follows from $s\ge0$.

On $\Gamma_1(a)$, write $z=\varphi^*(\zeta)$ and
$w=\psi^*(\zeta)$. We have $z,w\in\overline\D$ and
$|z-a|\le|1-\overline az|$. Split $I_1(a)$ as
\[
 I_1(a)=I_{1,\mathrm{in}}(a)+I_{1,\mathrm{mid}}(a)+I_{1,\mathrm{out}}(a),
\]
where the three integrals correspond to $z\in Q_{j_0}(a)$,
$z\in Q_{N_a}(a)\setminus Q_{j_0}(a)$, and $z\notin Q_{N_a}(a)$,
respectively. To bound $I_{1,\mathrm{in}}(a)$ by $\lambda_{p,s}(b_{j_0})$,
put $E_{\mathrm{in}}(a)=\Gamma_1(a)\cap(\varphi^*)^{-1}(Q_{j_0}(a))$.
Since $|a-b_{j_0}|=(L_{j_0}-1)h$ and $|1-\overline aw|\ge h$,
we have
\[
 |1-\overline{b_{j_0}}w|
 \le L_{j_0}|1-\overline aw|,
 \qquad w\in\overline\D.
\]
On $E_{\mathrm{in}}(a)$, the definition of $\Gamma_1(a)$
and Lemma~\ref{lem:power} give
\[
 \begin{aligned}
 \left|
 1-
 \left(
 \frac{1-\overline az}
      {1-\overline aw}
 \right)^t
 \right| \le
 M_t\left|
 1-
 \frac{1-\overline az}
      {1-\overline aw}
 \right|
 \le
 M_t\frac{|z-w|}
 {|1-\overline aw|}.
 \end{aligned}
\]
Since $|1-\overline az|\ge h$ and $\alpha=pt-1$, we have
$h^\alpha|1-\overline az|^{-pt}\le h^{-1}$. Hence
\[
 \begin{aligned}
 h^\alpha I_{1,\mathrm{in}}(a)
 &\le M_t^ph^{-1}
 \int_{E_{\mathrm{in}}(a)}
 \left|
 \frac{z-w}{1-\overline aw}
 \right|^p dm\\
 &\le M_t^pL_{j_0}^ph^{-1}
 \int_{E_{\mathrm{in}}(a)}
 \left|
 \frac{z-w}
 {1-\overline{b_{j_0}}w}
 \right|^p dm.
 \end{aligned}
\]
As $E_{\mathrm{in}}(a)\subset(\varphi^*)^{-1}(Q_s(b_{j_0}))$,
the last integral is at most $\lambda_{p,s}(b_{j_0})$. Using
$1-|b_{j_0}|=L_{j_0}h$, we obtain
\[
 h^\alpha I_{1,\mathrm{in}}(a)
 \le
 M_t^pL_{j_0}^{p+1}
 \frac{\lambda_{p,s}(b_{j_0})}
 {1-|b_{j_0}|}.
\]
Since $L_{j_0}$ depends only on $s$ and
$1-|b_{j_0}|=L_{j_0}h\to0$, taking boundary limsups gives
\[
 \limsup_{|a|\to1^-}
 h^\alpha I_{1,\mathrm{in}}(a)
 \lesssim_{p,s,t}
 \limsup_{|b|\to1^-}
 \frac{\lambda_{p,s}(b)}
 {1-|b|}.
\]

On the integration domain of $I_{1,\mathrm{out}}(a)$, we have
$|A_a|\ge|z-a|\ge2^{N_a+1}h\ge2^{s-1}$ by the choice of $N_a$.
Together with $|A_a/B_a|\le2$ on $\Gamma_1(a)$, this gives
\[
 \begin{aligned}
 |A_a|^{-pt}|1-(A_a/B_a)^t|^p
 &\le |A_a|^{-pt}
 (1+|A_a/B_a|^t)^p\\
 &\le2^{-pt(s-1)}(1+2^t)^p.
 \end{aligned}
\]
Thus $I_{1,\mathrm{out}}(a)\le2^{-pt(s-1)}(1+2^t)^p$ because
$m(\T)=1$, and $h^\alpha I_{1,\mathrm{out}}(a)\to0$ as $|a|\to1^-$
since $\alpha>0$.

To estimate $I_{1,\mathrm{mid}}(a)$, partition its integration
domain into the sets
\[
 E_j(a)=\Gamma_1(a)\cap(\varphi^*)^{-1}
 \bigl(Q_j(a)\setminus Q_{j-1}(a)\bigr),
 \qquad j_0<j\le N_a.
\]
We bound the integral on $E_j(a)$ by $\lambda_{p,s}(b_j)$.
For $\zeta\in E_j(a)$, the conditions $z\notin Q_{j-1}(a)$ and
$\zeta\in\Gamma_1(a)$ give
\[
 |A_a|\ge|z-a|\ge2^jh,
 \qquad
 |B_a|\ge|A_a|/2\ge2^{j-1}h.
\]
Since $L_j=2^{j-s+1}$ and $s\ge0$, we can compare the denominators by
\[
 |a-b_j|=(L_j-1)h\le2^{j+1}h\le4|B_a|,
 \qquad |1-\overline{b_j}w|\le |B_a|+|a-b_j|\le5|B_a|.
\]
Lemma~\ref{lem:power} then gives
\[
 |1-(A_a/B_a)^t|
 \le M_t|a|\frac{|z-w|}{|B_a|}
 \le5M_t\left|\frac{z-w}{1-\overline{b_j}w}\right|.
\]
Using $|A_a|\ge2^jh$ and $E_j(a)\subset(\varphi^*)^{-1}(Q_s(b_j))$ in
the definition of $\lambda_{p,s}(b_j)$, we obtain
\[
 \begin{aligned}
  \int_{E_j(a)}
 |A_a|^{-pt}|1-(A_a/B_a)^t|^p\,dm \le
 (5M_t)^p(2^jh)^{-pt}\lambda_{p,s}(b_j).
 \end{aligned}
\]
Since $\alpha=pt-1$ and $1-|b_j|=2^{j-s+1}h$, we have
\[
 h^\alpha(2^jh)^{-pt}
 =\frac{2^{1-s}2^{-j\alpha}}{1-|b_j|}.
\]
Summing over $j_0<j\le N_a$ gives
\begin{equation}
 h^\alpha I_{1,\mathrm{mid}}(a)
 \lesssim_{p,s,t}
 \sum_{j=j_0+1}^{N_a}
 2^{-j\alpha}
 \frac{\lambda_{p,s}(b_j)}{1-|b_j|}.
 \label{eq:uniform-middle-sum}
\end{equation}

Fix $0<\varepsilon<1/2$ and split the sum in
\eqref{eq:uniform-middle-sum} at $1-|b_j|=\varepsilon$.
Put $M_\varepsilon=\sup_{1-|b|<\varepsilon}\lambda_{p,s}(b)/(1-|b|)$.
The bound by the two kernel tests and the boundedness of $T$ give
$M_\varepsilon<\infty$ for sufficiently small $\varepsilon$. For
$1-|b_j|<\varepsilon$ we have
\[
 \sum_{\substack{j_0<j\le N_a\\1-|b_j|<\varepsilon}}
 2^{-j\alpha}\frac{\lambda_{p,s}(b_j)}{1-|b_j|}
 \le M_\varepsilon\sum_{j>j_0}2^{-j\alpha}
 \lesssim_\alpha M_\varepsilon.
\]

For $b\in\D$, the bounds $|\varphi^*-\psi^*|\le2$ and
$|1-\overline b\varphi^*|,|1-\overline b\psi^*|\ge1-|b|$ give
\[
 \frac{\lambda_{p,s}(b)}{1-|b|}
 \le\frac{2^{p+1}}{(1-|b|)^{p+1}},
\]
since $m(\T)=1$. For $1-|b_j|\ge\varepsilon$, the quotient
at $b_j$ is therefore at most $2^{p+1}\varepsilon^{-(p+1)}$.
Also, $1-|b_j|=2^{j-s+1}h$ implies
$j\ge\log_2(2^{s-1}\varepsilon/h)$, so
\[
 \sum_{\substack{j_0<j\le N_a\\
  1-|b_j|\ge\varepsilon}}2^{-j\alpha}
 \lesssim_{s,\alpha}
 \left(\frac h\varepsilon\right)^\alpha.
\]
The terms in \eqref{eq:uniform-middle-sum} with
$1-|b_j|\ge\varepsilon$ therefore contribute at most
$C_{p,s,t}\varepsilon^{-(p+1+\alpha)}h^\alpha$. We obtain
\[
 h^\alpha I_{1,\mathrm{mid}}(a)
 \le C_{p,s,t}
 \left(M_\varepsilon+
 \varepsilon^{-(p+1+\alpha)}h^\alpha\right).
\]
For fixed $\varepsilon$, the term
$\varepsilon^{-(p+1+\alpha)}h^\alpha$ tends to zero as $|a|\to1^-$.
Then $M_\varepsilon$ decreases to the boundary limsup as
$\varepsilon\to0^+$. Thus
\[
 \limsup_{|a|\to1^-}
 h^\alpha I_{1,\mathrm{mid}}(a)
 \lesssim_{p,s,t}
 \limsup_{|b|\to1^-}
 \frac{\lambda_{p,s}(b)}{1-|b|}.
\]
The bounds for $h^\alpha I_{1,\mathrm{in}}(a)$ and
$h^\alpha I_{1,\mathrm{out}}(a)$ now give the same limsup bound for
$h^\alpha I_1(a)$. Interchanging $\varphi$ and $\psi$ gives it for
$h^\alpha I_2(a)$. Using
$\norm{T\widetilde k_{a,p,t}}_{H^p}^p
\le h^\alpha(I_1(a)+I_2(a))$, we obtain
\[
 \limsup_{|a|\to1^-}
 \norm{T\widetilde k_{a,p,t}}_{H^p}^p
 \lesssim_{p,s,t}
 \limsup_{|a|\to1^-}
 \frac{\lambda_{p,s}(a)}{1-|a|}.
\]
The corresponding estimate for $k_{a,p,t}$
follows from \eqref{eq:normalizations}.
\end{proof}

The identity \eqref{eq:limsup-general} yields the corresponding counting estimate.

\begin{corollary}
\label{cor:uniform-counting}
Let $0<p<\infty$, $s\ge0$, and $t>1/p$. For all analytic self-maps
$\varphi,\psi$ of $\D$,
\[
 \limsup_{|a|\to1^-}
 (1-|a|^2)^{pt-1}
 \int_{\C}|w|^{p-2}
 N_{F_{a,t}^{\varphi,\psi}}(w)\,dA(w)
 \asymp_{p,s,t}
 \limsup_{|a|\to1^-}
 \frac{\lambda_{p,s}^{\varphi,\psi}(a)}{1-|a|}.
\]
\end{corollary}

\begin{proof}
Combine \eqref{eq:limsup-general} with Proposition~\ref{prop:uniform-kernel-lambda}.
\end{proof}

\section{M\"obius counting criteria and essential norm lower bounds}
\label{sec:consequences}

For $0<p<\infty$, set
\begin{equation}
 \begin{aligned}
 G_a^{\varphi,\psi}(z)
 &=\sigma_a(\varphi(z))-\sigma_a(\psi(z))
 =\frac{a-\varphi(z)}{1-\overline a\varphi(z)}
  -\frac{a-\psi(z)}{1-\overline a\psi(z)},\\[2mm]
 \Dmass_p^{\varphi,\psi}(a)
 &=\int_\C |w|^{p-2}
 N_{G_a^{\varphi,\psi}}(w)\,dA(w).
 \end{aligned}
 \label{eq:mobius-definition}
\end{equation}

\begin{corollary}
\label{cor:full-range}
Let $0<p<\infty$, and let $\varphi,\psi$ be analytic self-maps of
$\D$. The following conditions are equivalent:
\begin{enumerate}[label=\textup{(\roman*)},itemsep=2pt,topsep=3pt]
\item $C_\varphi-C_\psi$ is compact on $H^p$;

\item
\[
 \lim_{|a|\to1^-}(1-|a|^2)^{pt-1}
 \int_\C |w|^{p-2}N_{F_{a,t}^{\varphi,\psi}}(w)\,dA(w)=0
\]
for some, equivalently for every, $t>1/p$;

\item
\[
 \lim_{|a|\to1^-}
 \frac{1}{1-|a|^2}
 \int_{\C}
 N_{\sigma_a\circ\varphi-\sigma_a\circ\psi}(w)\,dA(w)
 =0.
\]
\end{enumerate}
If $p>1$, these conditions are also equivalent to
\[
 \lim_{|a|\to1^-}
 \frac{1}{1-|a|^2}
 \int_{\C}|w|^{p-2}
 N_{\sigma_a\circ\varphi-\sigma_a\circ\psi}(w)\,dA(w)
 =0.
\]
\end{corollary}

\begin{proof}
By \eqref{eq:limsup-general} and Proposition~\ref{prop:kernel-criterion},
\textup{(i)} and \textup{(ii)} are equivalent.

To pass to the M\"obius difference, use
$G_a^{\varphi,\psi}=-(1-|a|^2)F_{a,1}^{\varphi,\psi}/\overline a$
for $a\ne0$. If $p>1$, then $t=1$ is admissible in
\eqref{eq:limsup-general}, and the scaling identity in
Lemma~\ref{lem:HSN} gives
\[
 (1-|a|^2)^{p-1}\mathcal N_p(F_{a,1}^{\varphi,\psi})
 =\frac{|a|^p}{1-|a|^2}\Dmass_p^{\varphi,\psi}(a).
\]
Since $|a|^p\to1$ as $|a|\to1^-$, it follows that
\begin{equation}
 \limsup_{|a|\to1^-}\norm{Tk_{a,p,1}}_{H^p}^p
 =\frac{p^2}{2}\limsup_{|a|\to1^-}
 \frac{\Dmass_p^{\varphi,\psi}(a)}{1-|a|^2}.
 \label{eq:exact-mobius-limsup}
\end{equation}
For $p=2$, Proposition~\ref{prop:kernel-criterion} and
\eqref{eq:exact-mobius-limsup} show that \textup{(iii)} is equivalent
to compactness on $H^2$. Compactness on $H^2$ is equivalent to
compactness on $H^p$ for every $0<p<\infty$ by
\cite[Theorem~1.1]{DoubtsovRutsky2025}. Finally, for $p>1$,
Proposition~\ref{prop:kernel-criterion} and
\eqref{eq:exact-mobius-limsup} give the weighted counting criterion.
\end{proof}

\begin{remark}
\label{rem:weighted-endpoint-failure}
For $0<p\le1$, the weighted counting condition is sufficient for
compactness. Indeed, $|G_a^{\varphi,\psi}|\le2$, so its counting
function vanishes for $|w|>2$. Since $1\le2^{2-p}|w|^{p-2}$
for $0<|w|\le2$, we have
$\Dmass_2^{\varphi,\psi}(a)\le2^{2-p}\Dmass_p^{\varphi,\psi}(a)$,
and Corollary~\ref{cor:full-range}\textup{(iii)} applies.

To see that the weighted condition can fail for a compact difference,
fix $0<r<1$ and take $\varphi(z)=rz$, $\psi=0$.
The dilation $C_\varphi$ is compact on every $H^p$ and $C_0$ has
rank one. For real $0<a<1$,
$G_a^{\varphi,0}(z)=-(1-a^2)rz/(1-arz)$, so $G_a^{\varphi,0}(0)=0$.
By \eqref{eq:HSN},
\[
 \frac{\Dmass_p^{\varphi,0}(a)}{1-a^2}
 =\frac{2}{p^2}(1-a^2)^{p-1}
 \left\|\frac{rz}{1-arz}\right\|_{H^p}^p.
\]
As $a\to1^-$, the functions $rz/(1-arz)$ converge uniformly on
$\overline\D$ to the nonzero function $rz/(1-rz)$. Thus the quotient
has a positive limit for $p=1$ and tends to infinity for $0<p<1$.
\end{remark}

For $1<p<\infty$, the kernels $k_{a,p,t}$ also give a lower bound
for the essential norm.

\begin{proposition}
\label{prop:essential-lower}
Let $1<p<\infty$ and $t>1/p$. Then
\[
 \norm{T}_{e,H^p}^p
 \ge
 \frac{p^2}{2B_{p,t}^p}
 \limsup_{|a|\to1^-}
 (1-|a|^2)^{pt-1}
 \mathcal N_p(F_{a,t}^{\varphi,\psi}).
\]
\end{proposition}

\begin{proof}
The kernels $k_{a,p,t}$ are bounded in the reflexive space $H^p$
and converge to zero uniformly on compact subsets of $\D$ as $|a|\to1^-$.
Point evaluations identify every weak subsequential limit with zero,
so $k_{a,p,t}\rightharpoonup0$ as $|a|\to1^-$. For every compact
$K:H^p\to H^p$, it follows that $\norm{Kk_{a,p,t}}_{H^p}\to0$ as
$|a|\to1^-$. Since $\norm{k_{a,p,t}}_{H^p}\le B_{p,t}$,
\[
 \limsup_{|a|\to1^-}\norm{Tk_{a,p,t}}_{H^p}
 \le B_{p,t}\norm{T-K}_{H^p\to H^p}.
\]
Taking the infimum over compact $K$ and applying
\eqref{eq:limsup-general} gives the desired inequality.
\end{proof}

\section{Uniform essential norm estimates for \texorpdfstring{$p\ge2$}{p>=2}}
\label{sec:Hilbert}

For $p=2$, we prove Theorem~\ref{thm:uniform-essential} by
estimating a weighted Bergman embedding with two kernel tests at $a$.
For $p>2$, we use the measure induced by $(\varphi^*,\psi^*)$.
The difference embedding for this measure is estimated by local
derivative bounds and the $p$-variation of the values along dyadic chains.

Let $A_1^2$ be the weighted Bergman space of analytic functions $f$
on $\D$ with
\[
 \norm{f}_{A_1^2}^2=\int_\D |f|^2\,dA_1<\infty ,
 \qquad dA_1(z)=2(1-|z|^2)\,dA(z).
\]
For an analytic self-map $\chi$ of $\D$, put
$W_\chi f=\chi'(f\circ\chi)$ and $S=W_\varphi-W_\psi$. Thus
$Sf(z)=\varphi'(z)f(\varphi(z))-\psi'(z)f(\psi(z))$ for $z\in\D$,
and $(Tg)'=Sg'$. For $g\in H^2$,
\begin{equation}
 \norm{g}_{H^2}^2
 \le |g(0)|^2+\norm{g'}_{A_1^2}^2
 \le2\norm{g}_{H^2}^2.
 \label{eq:derivative-equivalence}
\end{equation}
Indeed, $\norm{(z^n)'}_{A_1^2}^2=2n/(n+1)$ for $n\ge1$,
and the monomials are orthogonal in $A_1^2$.

For $0<r,\delta<1$ and a finite positive Borel measure $\eta$ on $\D$,
put $G_r=\{z\in\D:\rho(z)<r\}$ and
$\widehat\eta_{1,\delta}(a)=\eta(\Delta(a,\delta))/(1-|a|)^3$ for $a\in\D$.
For a nonnegative measurable function $v$, write
$((v\,dA_1)\circ\chi^{-1})(E)=\int_{\chi^{-1}(E)}v\,dA_1$.
For $\beta\ge4$, define
\begin{align*}
 \omega
 &=(\rho^2|\varphi'|^2dA_1)\circ\varphi^{-1}
   +(\rho^2|\psi'|^2dA_1)\circ\psi^{-1},\\
 \tau^\beta
 &=((1-\rho)^\beta|\varphi'-\psi'|^2dA_1)\circ\varphi^{-1}
   +((1-\rho)^\beta|\varphi'-\psi'|^2dA_1)\circ\psi^{-1},\\
 \tau_r
 &=(\mathbf1_{G_r}|\varphi'-\psi'|^2dA_1)\circ\varphi^{-1}
   +(\mathbf1_{G_r}|\varphi'-\psi'|^2dA_1)\circ\psi^{-1}.
\end{align*}
Since $\varphi,\psi\in H^\infty\subset H^2$,
\eqref{eq:derivative-equivalence} gives $\varphi',\psi'\in A_1^2$.
Since $0\le\rho<1$, the three measures are finite.
Lemma~\ref{lem:external-embedding} is Lemma~3.10 of
\cite{ChoeChoiKooPark2022}, with $\sigma_r$ there denoted by
$\tau_r$ here.

\begin{lemma}
\label{lem:external-embedding}
Let $0<r,\delta<1$ and $\nu=\omega+\tau_r$. Then
\[
 \norm{Sf}_{A_1^2}^2
 \le
 C(r,\delta)
 \int_\D |f|^2\widehat\nu_{1,\delta}\,dA_1,
 \qquad f\in A_1^2,
\]
where $C(r,\delta)$ is independent of $\varphi$ and $\psi$.
\end{lemma}

Our next estimate uses $\widetilde k_{a,2,1}$ and
$\widetilde k_{a,2,2}$ evaluated at the same point $a$, with a
constant independent of $\beta$. Related estimates with auxiliary
points and several kernels are given in
\cite[(4.6)]{ChoeChoiKooYang2020} and
\cite[Lemma~3.9]{ChoeChoiKooPark2022}.

\begin{lemma}
\label{lem:two-kernel}
Let $0<\delta<1$, $\beta\ge4$, and $\mu=\omega+\tau^\beta$.
For $|a|\ge1/2$,
\begin{equation}
 \widehat\mu_{1,\delta}(a)
 \lesssim_\delta
 \norm{T\widetilde k_{a,2,1}}_{H^2}^2
 +
 \norm{T\widetilde k_{a,2,2}}_{H^2}^2.
 \label{eq:two-kernel}
\end{equation}
\end{lemma}

\begin{proof}
Put $h=1-|a|$. For $z\in\Delta(a,\delta)$, $w\in\D$ and
$A,B\in\C$, set $\rho_0=d(z,w)$ and
\[
 U=\frac{h}{1-\overline az},
 \qquad V=\frac{h}{1-\overline aw},
 \qquad D_q=AU^q-BV^q,\quad q=2,3.
\]
For these variables,
\begin{equation}
 |U|\asymp_\delta1,\qquad
 |U|,|V|\le1,\qquad
 |U-V|\asymp_\delta\rho_0,\qquad
 |V|\gtrsim_\delta1-\rho_0.
 \label{eq:UV-geometry}
\end{equation}
The bounds $|U|,|V|\le1$ follow from $|1-\overline a\zeta|\ge h$
for $\zeta\in\D$. Write $z=\sigma_a(v)$, with $|v|<\delta$. Then
\[
 1-\overline az=\frac{1-|a|^2}{1-\overline av},
 \qquad
 1-\overline wz
 =\frac{1-\overline wa+(\overline w-\overline a)v}
        {1-\overline av}.
\]
Since $|w-a|\le|1-\overline wa|$, the term involving $v$ in the
second numerator has modulus at most $\delta|1-\overline wa|$.
Using $1-\delta\le|1-\overline av|\le1+\delta$, we obtain
\[
 |1-\overline az|\asymp_\delta h,\qquad
 |1-\overline wz|\asymp_\delta|1-\overline wa|.
\]
Also, $1-|z|^2=(1-|a|^2)(1-|v|^2)/|1-\overline av|^2
\asymp_\delta h$. As $|a|\ge1/2$, it follows that
\[
 |U-V|
 =\frac{h|a|\,|z-w|}
 {|1-\overline az|\,|1-\overline aw|}
 \asymp_\delta\frac{|z-w|}{|1-\overline wz|}=\rho_0.
\]
For the bound on $|V|$, write $w=\sigma_z(\eta)$, where
$|\eta|=\rho_0$. Then
\[
 |1-\overline wz|=\frac{1-|z|^2}{|1-z\overline\eta|}
 \le\frac{1-|z|^2}{1-\rho_0}\lesssim_\delta\frac{h}{1-\rho_0}.
\]
Together with $|1-\overline wz|\asymp_\delta|1-\overline wa|$,
this gives the lower bound for $|V|$ in \eqref{eq:UV-geometry}.

To estimate $\rho_0|A|$ and $(1-\rho_0)^2|A-B|$, use the identities
\[
 D_3-VD_2=AU^2(U-V),\qquad
 (A-B)V^2=D_2-A(U^2-V^2).
\]
Using \eqref{eq:UV-geometry} and
$|U^2-V^2|\le2|U-V|\lesssim_\delta\rho_0$, we obtain
\[
 \begin{aligned}
 \rho_0|A|&\lesssim_\delta |A|\,|U|^2|U-V|
 =|D_3-VD_2|\le|D_2|+|D_3|,\\
 (1-\rho_0)^2|A-B|&\lesssim_\delta |D_2|+\rho_0|A|
 \lesssim_\delta |D_2|+|D_3|.
 \end{aligned}
\]
Squaring these estimates and using
$(1-\rho_0)^\beta\le(1-\rho_0)^4$ for $\beta\ge4$ yields
\begin{equation}
 \rho_0^2|A|^2+(1-\rho_0)^\beta|A-B|^2
 \lesssim_\delta |D_2|^2+|D_3|^2.
 \label{eq:pointwise-localization}
\end{equation}

For $\chi=\varphi,\psi$, put $E_\chi=\chi^{-1}(\Delta(a,\delta))$.
By the definitions of $\omega$ and $\tau^\beta$,
\[
 \mu(\Delta(a,\delta))
 =\sum_{\chi=\varphi,\psi}\int_{E_\chi}
 \bigl(\rho^2|\chi'|^2+(1-\rho)^\beta|\varphi'-\psi'|^2\bigr)\,dA_1.
\]
On $E_\varphi$, apply \eqref{eq:pointwise-localization} at
$z=\varphi(\zeta)$, $w=\psi(\zeta)$, $A=\varphi'(\zeta)$ and
$B=\psi'(\zeta)$. On $E_\psi$, interchange $\varphi$ and $\psi$.
For $q=2,3$, set
$\ell_{a,q}(u)=h^{q-3/2}(1-\overline au)^{-q}$.
By the definition of $S$, the two choices give
$D_q=h^{3/2}(S\ell_{a,q})(\zeta)$ and
$D_q=-h^{3/2}(S\ell_{a,q})(\zeta)$, respectively. Thus
\[
 \mu(\Delta(a,\delta))
 \lesssim_\delta h^3\sum_{q=2}^3\norm{S\ell_{a,q}}_{A_1^2}^2.
\]
Since $(\widetilde k_{a,2,1})'=\overline a\,\ell_{a,2}$ and
$(\widetilde k_{a,2,2})'=2\overline a\,\ell_{a,3}$, the identity
$(Tf)'=Sf'$, \eqref{eq:derivative-equivalence} and $|a|\ge1/2$ give
\[
 \norm{S\ell_{a,2}}_{A_1^2}^2+\norm{S\ell_{a,3}}_{A_1^2}^2
 \lesssim \norm{T\widetilde k_{a,2,1}}_{H^2}^2
          +\norm{T\widetilde k_{a,2,2}}_{H^2}^2.
\]
Dividing by $h^3$ proves \eqref{eq:two-kernel}.
\end{proof}

\begin{proposition}
\label{prop:uniform-H2-lambda}
For every $s\ge0$ and all analytic self-maps $\varphi,\psi$ of $\D$,
\[
 \norm{T}_{e,H^2}^2
 \asymp_s
 \limsup_{|a|\to1^-}
 \frac{\lambda_{2,s}^{\varphi,\psi}(a)}{1-|a|}.
\]
\end{proposition}

\begin{proof}
For the lower estimate,
Proposition~\ref{prop:uniform-kernel-lambda} with $p=2$ and $t=1$
gives
\[
 \limsup_{|a|\to1^-}
 \frac{\lambda_{2,s}^{\varphi,\psi}(a)}{1-|a|}
 \lesssim_s
 \limsup_{|a|\to1^-}
 \norm{Tk_{a,2,1}}_{H^2}^2
 \le
 \norm{T}_{e,H^2}^2,
\]
since the normalized reproducing kernels converge weakly to zero.

For the upper estimate, fix $r=\delta=1/2$ and $\beta=4$, and put
$\nu=\omega+\tau_r$ and $\mu=\omega+\tau^\beta$. Since
$1-\rho>1-r$ on $G_r$, we have $\nu\le16\mu$.
Following the proof of Theorem~1.2 in \cite{ChoeChoiKooPark2022}, set
$P_ng=\sum_{k>n}c_kz^k$ for $g=\sum_{k\ge0}c_kz^k$.
Since $I-P_n$ has finite rank, $\norm{P_n}=1$, and
$\norm{KP_n}\to0$ as $n\to\infty$ for every compact $K$,
we have $\norm{T}_{e,H^2}=\lim_{n\to\infty}\norm{TP_n}$.

For $\norm g_{H^2}\le1$, put $g_n=P_ng$. By
Lemma~\ref{lem:external-embedding} and
\eqref{eq:derivative-equivalence}, with an absolute constant $C$,
\[
 \norm{Tg_n}_{H^2}^2
 \le |(Tg_n)(0)|^2+C\int_\D |g_n'|^2\widehat\nu_{1,\delta}\,dA_1.
\]
The bound
\[
 |(Tg_n)(0)|
 \le \frac{|\varphi(0)|^{n+1}}{\sqrt{1-|\varphi(0)|^2}}
     +\frac{|\psi(0)|^{n+1}}{\sqrt{1-|\psi(0)|^2}}
\]
tends to zero uniformly for $\norm g_{H^2}\le1$ as $n\to\infty$.
Fix $0<\tau<1$. On $\tau\D$ the weight is bounded by
$\nu(\D)/(1-\tau)^3$, and orthogonality gives
\[
 \int_{\tau\D}|g_n'|^2\widehat\nu_{1,\delta}\,dA_1
 \le \frac{\nu(\D)}{(1-\tau)^3}\sup_{k>n}2k\tau^{2k}
 \longrightarrow 0\qquad(n\to\infty).
\]
On $|a|>\tau$, \eqref{eq:derivative-equivalence} gives
$\norm{g_n'}_{A_1^2}^2\le2$, so the integral over this set is
at most $2\sup_{|a|>\tau}\widehat\nu_{1,\delta}(a)$.
All bounds hold uniformly for $\norm g_{H^2}\le1$.
Letting first $n\to\infty$ for fixed $\tau$ and then
$\tau\to1^-$ yields
\begin{equation}
 \norm{T}_{e,H^2}^2
 \lesssim
 \limsup_{|a|\to1^-}\widehat\nu_{1,\delta}(a),
 \label{eq:essential-via-nu}
\end{equation}
with an absolute constant.

To estimate the right side of \eqref{eq:essential-via-nu}, use
$\nu\le16\mu$, Lemma~\ref{lem:two-kernel}, \eqref{eq:normalizations},
and Proposition~\ref{prop:uniform-kernel-lambda} with $p=2$ and $t=1,2$.
They give
\[
 \limsup_{|a|\to1^-}\widehat\nu_{1,\delta}(a)
 \lesssim
 \limsup_{|a|\to1^-}
 \sum_{q=1}^2
 \norm{T\widetilde k_{a,2,q}}_{H^2}^2
 \lesssim_s
 \limsup_{|a|\to1^-}
 \frac{\lambda_{2,s}^{\varphi,\psi}(a)}{1-|a|}.
\]
Combined with \eqref{eq:essential-via-nu}, this proves the upper estimate.
\end{proof}

\begin{proof}[Proof of Theorem~\ref{thm:uniform-essential} for $p=2$]
Propositions~\ref{prop:uniform-H2-lambda} and
\ref{prop:uniform-kernel-lambda}, with $s=0$, $p=2$, and $t=1$,
together with \eqref{eq:exact-mobius-limsup}, give
\[
 \norm{T}_{e,H^2}^2
 \asymp
 \limsup_{|a|\to1^-}\norm{Tk_{a,2,1}}_{H^2}^2
 =
 2\limsup_{|a|\to1^-}
 \frac{\Dmass_2^{\varphi,\psi}(a)}{1-|a|^2}.
\]
Thus \eqref{eq:mobius-definition} with $p=2$ gives
\eqref{eq:uniform-essential}. Since $B_{2,1}=1$, Proposition~\ref{prop:essential-lower} also gives
\[
 \norm{T}_{e,H^2}^2
 \ge
 2\limsup_{|a|\to1^-}
 \frac{\Dmass_2^{\varphi,\psi}(a)}{1-|a|^2}.
\]
For $\varphi(z)=z$ and $\psi=0$, we have $T=I-C_0$ and
$\norm{T}_{e,H^2}=1$. By \eqref{eq:HSN},
$\Dmass_2^{z,0}(a)=(1-|a|^2)/2$, so the constant $2$ is sharp.
\end{proof}

The $H^2$ essential norm upper estimate in
\cite[Lemma~3.9 and the proof of Theorem~1.2]{ChoeChoiKooPark2022}
uses six kernel tests at $a$ and auxiliary points.
Lemma~\ref{lem:two-kernel} requires only two kernel
powers at the same point $a$, with a constant
independent of $\varphi$ and $\psi$.
The upper estimate for $\norm{T}_{e,H^2}^2$ in terms of the
standard kernel can also be deduced from
\cite[Propositions~2.2, 2.3 and~2.6 and Lemma~2.5]{GNS2026}.
Applying their estimates (2.10) and the derivative bound in the
proof of Proposition~2.6 to Taylor tails, with the split used in
\eqref{eq:essential-via-nu}, bounds $\norm{T}_{e,H^2}^2$ by the
boundary limsups of the local measure ratios in their (2.11).
Their Propositions~2.2 and~2.3 bound these limsups by
$C\limsup_{|a|\to1^-}\norm{Tk_{a,2,1}}_{H^2}^2$.

\begin{lemma}
\label{lem:pullback-essential}
Let $1<p<\infty$, and let $\mu$ be the Borel measure
on $\overline{\D}^{\,2}$ defined by
\[
 \mu(E)=m\{\zeta\in\T:
 (\varphi^*(\zeta),\psi^*(\zeta))\in E\}
\]
for every Borel set $E\subset\overline{\D}^{\,2}$.
The map $\Delta_\mu f(z,w)=f(z)-f(w)$, defined on analytic polynomials, extends boundedly from $H^p$ to $L^p(\mu)$.
Put $T=C_\varphi-C_\psi$, and let $P_+$ be the Riesz
projection on $L^p(m)$. Then $\|\Delta_\mu\|=\|T\|$ and
\begin{equation}
 \|\Delta_\mu\|_e
 \le \|T\|_{e,H^p}
 \le \|P_+\|_{L^p\to L^p}\|\Delta_\mu\|_e.
 \label{eq:pullback-essential-comparison}
\end{equation}
In particular, the two essential norms are equal
when $p=2$.
\end{lemma}

\begin{proof}
Put $\Theta=(\varphi^*,\psi^*)$ and choose Borel representatives of
its components, assigning arbitrary values in $\overline\D$ on the
exceptional null set. For $r=p,p'$, where $p'=p/(p-1)$, the map
$U_r:L^r(\mu)\to L^r(m)$, $U_rF=F\circ\Theta$, is an isometry.
Let $J_0:H^p\to L^p(m)$ be the boundary embedding. For polynomials
$f$, $U_p\Delta_\mu f=J_0Tf$ and hence
$\|\Delta_\mu f\|_{L^p(\mu)}=\|Tf\|_{H^p}\le\|T\|\,\|f\|_{H^p}$.
By density, $\Delta_\mu$ extends boundedly to $H^p$ and
\begin{equation}
 U_p\Delta_\mu=J_0T,
 \qquad \|\Delta_\mu\|=\|T\|.
 \label{eq:pullback-identity}
\end{equation}
For the essential norm comparison, let $V=U_{p'}^*$ with
respect to the usual $L^p$ duality.
Then $\|V\|\le1$ and, for $F\in L^p(\mu)$ and $G\in L^{p'}(\mu)$,
\[
 \int_{\overline{\D}^{\,2}}(VU_pF)\overline G\,d\mu
 =\int_\T (F\circ\Theta)\overline{(G\circ\Theta)}\,dm
 =\int_{\overline{\D}^{\,2}}F\overline G\,d\mu.
\]
Thus $VU_p=I_{L^p(\mu)}$. Identifying $H^p$ with its boundary
space when applying $P_+$, we have
$\Delta_\mu=VJ_0T$ and $T=P_+U_p\Delta_\mu$ by
\eqref{eq:pullback-identity}. The essential norm inequalities
\begin{equation*}
 \|\Delta_\mu\|_e\le\|VJ_0\|\,\|T\|_{e,H^p}
 \le\|T\|_{e,H^p},\qquad
 \|T\|_{e,H^p}\le\|P_+\|\,\|\Delta_\mu\|_e
\end{equation*}
follow since composition with bounded operators preserves
compactness. For $p=2$, $P_+$ is an orthogonal projection of norm one.
\end{proof}

\subsection{The upper estimate for \texorpdfstring{\(p>2\)}{p>2}}

By Lemma~\ref{lem:pullback-essential}, it suffices to estimate the
essential norm of the difference embedding associated with the
measure induced by $(\varphi^*,\psi^*)$. We first prove an upper
estimate for an arbitrary finite positive Borel measure on
$\overline{\D}^{\,2}$.

For a finite positive Borel measure \(\mu\) on
\(\overline{\D}^{\,2}\), put
\begin{align}
 \lambda_{p,5}^{\mu}(a)
 ={}&\int_{\overline{\D}^{\,2}}\mathbf1_{Q_5(a)}(z)
       \left|\frac{z-w}{1-\overline a w}\right|^p\,d\mu(z,w)
 \notag\\
 &+\int_{\overline{\D}^{\,2}}\mathbf1_{Q_5(a)}(w)
       \left|\frac{z-w}{1-\overline a z}\right|^p\,d\mu(z,w).
 \label{eq:pair-measure-test}
\end{align}
For $K\ge1$, put
$\kappa_K=\sup_{1-|a|\le 2^{-K}}\lambda_{p,5}^{\mu}(a)/(1-|a|)$.

\begin{proposition}
\label{prop:dyadic-variation-upper}
Let \(p>2\). If \(\Delta_\mu\colon H^p\to L^p(\mu)\) is a
bounded extension of \(f\mapsto f(z)-f(w)\) on polynomials, then
\[
 \|\Delta_\mu\|_e^p\lesssim_p
 \limsup_{|a|\to1^-}\frac{\lambda_{p,5}^{\mu}(a)}{1-|a|}.
\]
\end{proposition}

\begin{proof}
Let $\mathscr D_k$ be the partition of $\T$ into half-open
dyadic arcs of normalized length $2^{-k}$ and put
$\mathscr D=\bigcup_{k\ge0}\mathscr D_k$. For $I\in\mathscr D$,
let $\ell_I=m(I)$, let $\zeta_I$ be its midpoint and put
$a_I=(1-\ell_I)\zeta_I$. For $z\in\overline\D$, set
$h_z=1-|z|$ and $\zeta_z=z/|z|$ if $z\ne0$, with $\zeta_0=1$.
We denote by $I_k(z)$ the unique arc of generation $k$
containing $\zeta_z$. All the maps $z\mapsto I_k(z)$ are Borel
measurable. We first work with polynomials $f$.

\smallskip
\noindent\textit{Step 1. Local derivative estimates.}
For $I\in\mathscr D$, put
\[
 b_I(f)=\ell_I\sup\{|f'(u)|:u\in\D,\,
 h_u\ge\ell_I/4,\ |u-\zeta_I|\le20\ell_I\}.
\]
We first show that
\begin{equation}
 \left\|\left(\sum_{I\ni\zeta}b_I(f)^2\right)^{1/2}
 \right\|_{L^p(m)}\lesssim_p\|f\|_{H^p}.
 \label{eq:dyadic-area-bound}
\end{equation}
Let $\zeta\in I$ and let $u$ satisfy the conditions in the
definition of $b_I(f)$. The disk $|v-u|<\ell_I/8$ lies in
$\D$, and its points satisfy $\ell_I/8\le h_v\le21\ell_I$
and $|v-\zeta|\le24\ell_I$, since
$|\zeta-\zeta_I|\le\pi\ell_I$. By the submean-value inequality
for $|f'|^2$,
\[
 b_I(f)^2\lesssim
 \int_{\substack{|v-\zeta|\le192h_v\\
                 \ell_I/8\le h_v\le21\ell_I}}
 |f'(v)|^2\,dA(v).
\]
For fixed $v\in\D$ and $\zeta\in\T$, the condition
$h_v/21\le\ell_I\le8h_v$ holds for only a bounded number
of arcs $I\ni\zeta$, since there is exactly one such arc
of each generation. Thus
\[
 \sum_{I\ni\zeta}b_I(f)^2
 \lesssim
 \int_{|v-\zeta|\le192h_v}|f'(v)|^2\,dA(v).
\]
The Hardy-space area-integral inequality
\cite[Chap.~X, Sect.~1]{GarnettMarshall2005} now gives
\eqref{eq:dyadic-area-bound}. In particular, since $p>2$,
\begin{equation}
 \sum_{I\in\mathscr D}\ell_I b_I(f)^p
 \le\int_\T\left(\sum_{I\ni\zeta}b_I(f)^2\right)^{p/2}
 dm(\zeta)
 \lesssim_p\|f\|_{H^p}^p.
 \label{eq:dyadic-local-sum}
\end{equation}

\smallskip
\noindent\textit{Step 2. Variation of the dyadic center values.}
For a sequence $x=(x_k)_{k\ge0}$, let
\[
 V_p(x)=\sup_{k_0<\cdots<k_n}
 \left(\sum_{i=1}^n|x_{k_i}-x_{k_{i-1}}|^p\right)^{1/p},
\]
where the supremum is taken over all finite increasing
sequences of nonnegative integers. We claim that
\begin{equation}
 \|V_p((f(a_{I_k(\zeta)}))_{k\ge0})\|_{L^p(m)}
 \lesssim_p\|f\|_{H^p}.
 \label{eq:dyadic-variation-bound}
\end{equation}
To prove this, write
$e_k(\zeta)=f(a_{I_k(\zeta)})-f((1-2^{-k})\zeta)$.
The segment joining $a_{I_k(\zeta)}$ and
$(1-2^{-k})\zeta$ has length at most $\pi2^{-k}$ and lies
in the region defining $b_{I_k(\zeta)}(f)$. Hence
$|e_k(\zeta)|\le\pi b_{I_k(\zeta)}(f)$. Since
$V_p(e)\le2(\sum_k|e_k|^p)^{1/p}$, it follows from
\eqref{eq:dyadic-local-sum} that
\[
 \int_\T V_p((e_k(\zeta))_{k\ge0})^p\,dm(\zeta)
 \lesssim_p\sum_{I\in\mathscr D}\ell_I b_I(f)^p
 \lesssim_p\|f\|_{H^p}^p.
\]

Let $(\mathsf P_t)_{t\ge0}$ be the Poisson semigroup on $\T$,
which is contractive on $L^1(m)$ and $L^\infty(m)$.
Its Fourier multipliers $e^{-t|n|}$ give a strongly continuous
self-adjoint contraction semigroup on $L^2(m)$, with a bounded
holomorphic extension to $\Re t>0$.
By \cite[Corollary~6.1]{LeMerdyXu2012}, the $p$-variation of
$(\mathsf P_t f^*)_{t>0}$ has $L^p(m)$ norm bounded by
$C_p\|f\|_{H^p}$, since $p>2$. For $k\ge1$,
$f((1-2^{-k})\zeta)=\mathsf P_{-\log(1-2^{-k})}f^*(\zeta)$.
The times decrease with $k$, and the value at $k=0$ is obtained
by letting $t\to\infty$. Reversing any finite sequence of times
therefore gives
\[
 \|V_p((f((1-2^{-k})\zeta))_{k\ge0})\|_{L^p(m)}
 \lesssim_p\|f\|_{H^p}.
\]
Combining this estimate with the bound for $V_p(e)$, we
obtain \eqref{eq:dyadic-variation-bound}.

\smallskip
\noindent\textit{Step 3. Estimates along dyadic ancestor chains.}
We construct nonnegative weights $b(I)$, $I\in\mathscr D$,
such that
\begin{equation}
 |f(a_J)-f(a_L)|^p
 \le\sum_{I\in[L,J]}b(I),\qquad J\subseteq L,
 \label{eq:dyadic-chain-increment}
\end{equation}
and
\begin{equation}
 \sum_{I\in\mathscr D}\ell_I b(I)
 \lesssim_p\|f\|_{H^p}^p.
 \label{eq:dyadic-increment-sum}
\end{equation}
Here, for $J,L\in\mathscr D$ with $J\subseteq L$, we write
$[L,J]=\{K\in\mathscr D:J\subseteq K\subseteq L\}$.

For $I\in\mathscr D$, let $B(I)$ be the maximum of
$\sum_j|f(a_{J_j})-f(a_{L_j})|^p$ over all families of
pairwise disjoint intervals $[L_j,J_j]$ in the finite chain
of ancestors of $I$, including $I$. Disjointness means that
no node is shared, and the empty family is allowed. Denote
by $\operatorname{par}I$ the parent of $I$ and set
$B(\operatorname{par}\T)=0$ at the formal parent of $\T$.
Put $b(I)=B(I)-B(\operatorname{par}I)$. Since the chain for
$\operatorname{par}I$ is contained in that for $I$, we have
$b(I)\ge0$. For $J\subseteq L$, adjoining $[L,J]$ to a
maximizing family for $B(\operatorname{par}L)$ gives
\[
 |f(a_J)-f(a_L)|^p
 \le B(J)-B(\operatorname{par}L)
 =\sum_{I\in[L,J]}b(I),
\]
which proves \eqref{eq:dyadic-chain-increment}.

For $\zeta\in\T$, the endpoints of any family of pairwise
disjoint intervals on the chain ending at $I_k(\zeta)$
can be listed in increasing order of generation, omitting
degenerate intervals. It follows that
\[
 B(I_k(\zeta))
 \le V_p((f(a_{I_j(\zeta)}))_{j\ge0})^p.
\]
Since $\sum_{j=0}^k b(I_j(\zeta))=B(I_k(\zeta))$, the
monotone convergence theorem and
\eqref{eq:dyadic-variation-bound} give
\[
 \sum_{I\in\mathscr D}\ell_I b(I)
 =\int_\T\lim_{k\to\infty}B(I_k(\zeta))\,dm(\zeta)
 \lesssim_p\|f\|_{H^p}^p.
\]
This proves \eqref{eq:dyadic-increment-sum}.

\smallskip
\noindent\textit{Step 4. The difference embedding estimate.}
With the weights constructed in Steps 1 and 3, we prove that
\begin{equation}
 \int_{\overline{\D}^{\,2}}|f(z)-f(w)|^p\,d\mu(z,w)
 \lesssim_p\sum_{I\in\mathscr D}
 \lambda_{p,5}^{\mu}(a_I)\bigl(b_I(f)^p+b(I)\bigr).
 \label{eq:dyadic-measure-sum}
\end{equation}
Write $d_0=|z-w|$. We consider separately the pairs satisfying
$0<d_0\le\min(h_z,h_w)$ and those satisfying
$d_0>\min(h_z,h_w)$.

\smallskip
\noindent\textit{Case 1.} $0<d_0\le\min(h_z,h_w)$.
Choose $I=I_k(z)$ with $\ell_I/2<h_z\le\ell_I$.
Since $|h_z-h_w|\le d_0\le h_w$, we have
$h_w\ge h_z/2>\ell_I/4$. Also
$|z-\zeta_I|\le(\pi+1)\ell_I$ and
$|w-\zeta_I|\le(\pi+2)\ell_I$. By convexity, the segment
$[z,w]$ lies in the region defining $b_I(f)$, and hence
$|f(z)-f(w)|^p\le b_I(f)^p(d_0/\ell_I)^p$.
Denote by $E_I$ the Borel set of pairs assigned to $I$
in this way. On $E_I$, we have $z\in Q_5(a_I)$ and
$|1-\overline{a_I}w|\le(\pi+3)\ell_I$. Thus, by
\eqref{eq:pair-measure-test},
\[
 \int_{E_I}(d_0/\ell_I)^p\,d\mu
 \lesssim_p\lambda_{p,5}^{\mu}(a_I).
\]
Consequently,
\begin{equation}
 \int_{\{0<d_0\le\min(h_z,h_w)\}}
 |f(z)-f(w)|^p\,d\mu
 \lesssim_p\sum_{I\in\mathscr D}
 \lambda_{p,5}^{\mu}(a_I)b_I(f)^p.
 \label{eq:dyadic-near-pairs}
\end{equation}

\smallskip
\noindent\textit{Case 2.} $d_0>\min(h_z,h_w)$.
Put $\mathcal F=\{(z,w):d_0>\min(h_z,h_w)\}$.
For a pair $(z,w)\in\mathcal F$, let $\ell_0=2^{-k_0}$
be the smallest dyadic length at least
$\min\{1,\max(h_z,h_w,d_0)\}$, and set
$L_z=I_{k_0}(z)$ and $L_w=I_{k_0}(w)$.
Since $\max(h_z,h_w)\le2d_0$ and $d_0\le2$, we have
\begin{equation}
 h_z,h_w\le\ell_0,\qquad d_0/2\le\ell_0\le4d_0.
 \label{eq:dyadic-pair-scale}
\end{equation}
We estimate the three differences
$f(z)-f(a_{L_z})$, $f(a_{L_z})-f(a_{L_w})$ and
$f(a_{L_w})-f(w)$ separately.

The segment joining $a_{L_z}$ and $a_{L_w}$ has depth
at least $\ell_0$. By \eqref{eq:dyadic-pair-scale} and
$|z-\zeta_{L_z}|,|w-\zeta_{L_w}|\le(\pi+1)\ell_0$,
both endpoints of the segment are within
$(2\pi+5)\ell_0$ of $\zeta_{L_z}$. Its length is bounded
by an absolute multiple of $\ell_0$, and it lies in the
region defining $b_{L_z}(f)$. Therefore
\begin{equation}
 |f(a_{L_z})-f(a_{L_w})|
 \lesssim b_{L_z}(f).
 \label{eq:dyadic-center-link}
\end{equation}

To estimate $f(z)-f(a_{L_z})$, first suppose $h_z>0$
and choose $J_z=I_{k_1}(z)$ with
$\ell_{J_z}/2<h_z\le\ell_{J_z}$. Since $h_z\le\ell_0$,
we have $J_z\subseteq L_z$. The segment from $z$ to
$a_{J_z}$ has depth at least $\ell_{J_z}/2$ and length
at most $(\pi+2)\ell_{J_z}$, with both endpoints within
$(\pi+1)\ell_{J_z}$ of $\zeta_{J_z}$. By the definition
of $b_{J_z}(f)$ and \eqref{eq:dyadic-chain-increment},
\begin{equation}
 |f(z)-f(a_{L_z})|^p
 \lesssim_p b_{J_z}(f)^p+\sum_{I\in[L_z,J_z]}b(I).
 \label{eq:dyadic-endpoint-interior}
\end{equation}
If $h_z=0$, then $a_{I_k(z)}\to z$. Applying
\eqref{eq:dyadic-chain-increment} to $L_z,I_k(z)$
and letting $k\to\infty$, we obtain
\begin{equation}
 |f(z)-f(a_{L_z})|^p
 \le\sum_{k\ge k_0}b(I_k(z)).
 \label{eq:dyadic-endpoint-boundary}
\end{equation}
The estimates for $f(w)-f(a_{L_w})$ follow by interchanging
$z$ and $w$.

For $I\in\mathscr D$, define the Borel sets
\begin{align*}
 F_I^z&=\{(z,w)\in\mathcal F:\zeta_z\in I,\,
                    h_z\le\ell_I\le4d_0\},\\
 F_I^w&=\{(z,w)\in\mathcal F:\zeta_w\in I,\,
                    h_w\le\ell_I\le4d_0\}.
\end{align*}
By \eqref{eq:dyadic-pair-scale}, each arc $I$ used in
\eqref{eq:dyadic-endpoint-interior} and
\eqref{eq:dyadic-endpoint-boundary}, as well as $L_z$
in \eqref{eq:dyadic-center-link}, satisfies
$(z,w)\in F_I^z$. Similarly, each arc used in the
estimate for the $w$ endpoint satisfies $(z,w)\in F_I^w$.
Combining these estimates, we obtain
\begin{equation}
 |f(z)-f(w)|^p\lesssim_p\sum_{I\in\mathscr D}
 (\mathbf1_{F_I^z}+\mathbf1_{F_I^w})(z,w)
 \bigl(b_I(f)^p+b(I)\bigr),\qquad (z,w)\in\mathcal F.
 \label{eq:dyadic-far-pointwise}
\end{equation}

We next show that
\begin{equation}
 \mu(F_I^z)+\mu(F_I^w)
 \lesssim_p\lambda_{p,5}^{\mu}(a_I),
 \qquad I\in\mathscr D.
 \label{eq:dyadic-far-measure}
\end{equation}
For $(z,w)\in F_I^z$, we have $|z-a_I|\le(\pi+2)\ell_I$
and
\[
 |1-\overline{a_I}w|
 \le\ell_I+|\zeta_I-z|+d_0
 \le(\pi+2)\ell_I+d_0
 \le(4\pi+9)d_0.
\]
Thus $z\in Q_5(a_I)$ and the integrand of the first term
in \eqref{eq:pair-measure-test} is at least
$(4\pi+9)^{-p}$ on $F_I^z$. The second term has the same
lower bound on $F_I^w$. This proves
\eqref{eq:dyadic-far-measure}. By
\eqref{eq:dyadic-far-pointwise},
\eqref{eq:dyadic-far-measure} and Tonelli's theorem,
\begin{equation}
 \int_{\mathcal F}|f(z)-f(w)|^p\,d\mu
 \lesssim_p\sum_{I\in\mathscr D}
 \lambda_{p,5}^{\mu}(a_I)\bigl(b_I(f)^p+b(I)\bigr).
 \label{eq:dyadic-far-pairs}
\end{equation}
Since the diagonal contributes zero,
\eqref{eq:dyadic-near-pairs} and
\eqref{eq:dyadic-far-pairs} give
\eqref{eq:dyadic-measure-sum}.

\smallskip
\noindent\textit{Step 5. The essential norm estimate.}
Assume that the boundary limsup in the statement of the
proposition is finite. For $K\ge1$, put
\[
 \kappa_K=\sup_{1-2^{-K}\le|a|<1}
 \frac{\lambda_{p,5}^{\mu}(a)}{1-|a|}.
\]
Then $\kappa_K$ is finite for all sufficiently large $K$
and tends to the boundary limsup as $K\to\infty$.
Fix such a $K$. We show that
\begin{equation}
 \|\Delta_\mu f\|_{L^p(\mu)}^p
 \le C_p\kappa_K\|f\|_{H^p}^p+
 C_{p,K,\mu}
 \left(\sup_{|u|\le R_K}(|f(u)|+|f'(u)|)\right)^p,
 \label{eq:dyadic-finite-Bergman}
\end{equation}
where $R_K=1-2^{-(K+1)}$.

For $I\in\mathscr D_k$ with $k\ge K$, we have
$\lambda_{p,5}^{\mu}(a_I)\le\kappa_K\ell_I$. Thus,
by \eqref{eq:dyadic-local-sum} and
\eqref{eq:dyadic-increment-sum},
\[
 \sum_{k\ge K}\sum_{I\in\mathscr D_k}
 \lambda_{p,5}^{\mu}(a_I)\bigl(b_I(f)^p+b(I)\bigr)
 \lesssim_p\kappa_K\|f\|_{H^p}^p.
\]
For the finitely many arcs $I\in\mathscr D_k$ with
$k<K$, the points used in the definitions of $b_I(f)$
and $B(I)$ satisfy $|u|\le R_K$. Since $b(I)\le B(I)$,
the ancestor chains are finite and
$\lambda_{p,5}^{\mu}(a_I)<\infty$, we have
\[
 \sum_{k<K}\sum_{I\in\mathscr D_k}
 \lambda_{p,5}^{\mu}(a_I)\bigl(b_I(f)^p+b(I)\bigr)
 \le C_{p,K,\mu}
 \left(\sup_{|u|\le R_K}(|f(u)|+|f'(u)|)\right)^p.
\]
Substituting these two estimates into
\eqref{eq:dyadic-measure-sum} gives
\eqref{eq:dyadic-finite-Bergman} for polynomials $f$.
By polynomial approximation in $H^p$, the boundedness
of $\Delta_\mu$ and the locally uniform convergence
of the functions and their derivatives,
\eqref{eq:dyadic-finite-Bergman} holds for all $f\in H^p$.

For $0<r<1$, let $R_rf(u)=f(ru)$. By Montel's theorem,
$R_r$ is a compact contraction on $H^p$. For
$\|f\|_{H^p}\le1$ and $|u|\le R_K$, Cauchy's estimates
for the first two derivatives give
\[
 |f(u)-f(ru)|+|f'(u)-rf'(ru)|
 \lesssim_{p,K}1-r.
\]
Applying \eqref{eq:dyadic-finite-Bergman} to $f-R_rf$
and using $\|I-R_r\|\le2$, we obtain
\[
 \|\Delta_\mu(I-R_r)\|^p
 \le 2^pC_p\kappa_K+C_{p,K,\mu}(1-r)^p.
\]
Since $\Delta_\mu R_r$ is compact, it follows that
\[
 \|\Delta_\mu\|_e^p
 \le\limsup_{r\to1^-}\|\Delta_\mu(I-R_r)\|^p
 \lesssim_p\kappa_K.
\]
Letting $K\to\infty$ completes the proof.
\end{proof}

\begin{proof}[Proof of Theorem~\ref{thm:uniform-essential} for \(p>2\)]
Let $\mu$ be the measure in Lemma~\ref{lem:pullback-essential}.
By \eqref{eq:pair-measure-test},
$\lambda_{p,5}^{\mu}=\lambda_{p,5}^{\varphi,\psi}$.
By \eqref{eq:pullback-essential-comparison} and
Proposition~\ref{prop:dyadic-variation-upper},
\[
 \|T\|_{e,H^p}^p\lesssim_p
       \limsup_{|a|\to1^-}\frac{\lambda_{p,5}^{\varphi,\psi}(a)}{1-|a|}.
\]
By Proposition~\ref{prop:uniform-kernel-lambda} with \(s=5\)
and \(t=1\), and then \eqref{eq:exact-mobius-limsup},
\[
 \limsup_{|a|\to1^-}\frac{\lambda_{p,5}^{\varphi,\psi}(a)}{1-|a|}
 \asymp_p \limsup_{|a|\to1^-}\|Tk_{a,p,1}\|_{H^p}^p
 =\frac{p^2}{2}\limsup_{|a|\to1^-}
   \frac{\Dmass_p^{\varphi,\psi}(a)}{1-|a|^2}.
\]
Proposition~\ref{prop:essential-lower} with \(t=1\) provides
the reverse bound.
This proves \eqref{eq:uniform-essential}.
\end{proof}

\section{Failure of a uniform essential norm upper bound for \texorpdfstring{$1<p<2$}{1<p<2}}
\label{sec:sub-Hilbert}

Fix $1<p<2$. For each integer $N\ge2$ and $0<\varepsilon\le1/4$,
we construct analytic self-maps $\varphi_N,\psi_N$ of $\D$ such that,
with $T_N=C_{\varphi_N}-C_{\psi_N}$,
\begin{align*}
 \limsup_{|a|\to1^-}\frac{\Dmass_p^{\varphi_N,\psi_N}(a)}{1-|a|^2}
 &\asymp_p\frac{\varepsilon^p}{N},\\
 \norm{T_N}_{e,H^p}^p
 &\gtrsim_p\frac{\varepsilon^p}{N^{p/2}}.
\end{align*}
The constants will be independent of $N$ and $\varepsilon$. These
estimates prove Theorem~\ref{thm:sub-Hilbert-failure} by letting
$N\to\infty$ with $\varepsilon$ fixed. By
Proposition~\ref{prop:uniform-kernel-lambda} and
\eqref{eq:exact-mobius-limsup}, the same examples rule out a uniform
upper essential norm estimate in terms of
$\limsup_{|a|\to1^-}\norm{T_Nk_{a,p,t}}_{H^p}^p$ for any fixed
$t>1/p$.

Put
\[
 \zeta_n=e^{2\pi i(n-1)/N},\qquad
 \beta_n=2^{-(n+1)},\qquad
 M_n=\beta_n^{-1}=2^{n+1}
 \quad(1\le n\le N).
\]
We shall use the identities $\beta_{n+j}=2^{-j}\beta_n$
($1\le n\le n+j\le N$) and $M_n\beta_n=1$.
Define
\[
 \begin{aligned}
 L_n(z)&=\frac1N\sum_{k=0}^{N-1}
                (\overline{\zeta_n}z)^k,
 &c_n&=\frac{1-\beta_n}{1+\beta_n},\\
 q_N(z)&=\sum_{n=1}^Nc_nL_n(z)^2,
 &U_N(z)&=\frac{1-q_N(z)}{1+q_N(z)}.
 \end{aligned}
\]
With $\chi(w)=(w-1)/(w+1)$, set
\[
 S_N(z)=\frac{1+z^N}{1-z^N},\qquad
 \varphi_N=\chi(S_N+U_N),\qquad
 \psi_N=\chi(S_N+(1+\varepsilon)U_N).
\]

\begin{lemma}
\label{lem:sub-Hilbert-symbols}
The function $U_N$ is analytic in a neighborhood of
$\overline\D$ and satisfies
\[
 \operatorname{Re}U_N>0\quad\text{on }\overline\D,
 \qquad U_N(\zeta_n)=\beta_n
 \quad(1\le n\le N).
\]
The functions $\varphi_N$ and $\psi_N$ are analytic self-maps
of $\D$ that extend analytically to a neighborhood of
$\overline\D$. Moreover,
\[
 \{\zeta\in\T:|\varphi_N(\zeta)|=1\}
 =\{\zeta\in\T:|\psi_N(\zeta)|=1\}
 =\{\zeta_1,\ldots,\zeta_N\},
\]
$\varphi_N(\zeta_n)=\psi_N(\zeta_n)=1$ for $1\le n\le N$, and
\begin{equation}
 \bigl(\varphi_N(\T)\cup\psi_N(\T)\bigr)\cap\T=\{1\}.
 \label{eq:sub-Hilbert-boundary-contact}
\end{equation}
\end{lemma}

\begin{proof}
The geometric sum gives $L_n(\zeta_k)=\delta_{nk}$, while orthogonality of the $N$th roots of unity yields
\[
 \sum_{n=1}^N|L_n(\zeta)|^2
 =\frac1N\sum_{k=0}^{N-1}|\zeta|^{2k}=1,
 \qquad \zeta\in\T.
\]
Since $0<c_n<1$, we have $|q_N(\zeta)|\le\max_n c_n<1$ on $\T$.
The maximum modulus principle gives the same bound on $\overline\D$.
Thus $1+q_N$ has no zeros in a neighborhood of $\overline\D$,
so $U_N$ is analytic there and
\[
 \operatorname{Re}U_N(z)
 =\frac{1-|q_N(z)|^2}{|1+q_N(z)|^2}>0,
 \qquad
 U_N(\zeta_n)=\frac{1-c_n}{1+c_n}=\beta_n.
\]

Since $\operatorname{Re}S_N>0$ in $\D$, the functions
$S_N+U_N$ and $S_N+(1+\varepsilon)U_N$ take values in the
right half-plane. Thus $\varphi_N$ and $\psi_N$ are analytic
self-maps of $\D$. For $c\in\{1,1+\varepsilon\}$, we have
\[
 \chi(S_N+cU_N)
 =1-\frac{2(1-z^N)}{2+cU_N(z)(1-z^N)}.
\]
The denominator is nonzero on $\overline\D$. Indeed, it is
nonzero in $\D$ because
\[
 2+cU_N(z)(1-z^N)
 =(1-z^N)\bigl(S_N(z)+cU_N(z)+1\bigr)
\]
and the second factor has positive real part. On
$\T\setminus\{\zeta_1,\ldots,\zeta_N\}$, the same conclusion
follows from $\operatorname{Re}S_N=0$ and
$\operatorname{Re}U_N>0$, while at $\zeta_n$ the denominator
equals $2$. The denominator thus stays nonzero in a neighborhood of
$\overline\D$, so both symbols extend analytically across
$\T$ and equal $1$ at each $\zeta_n$.
For $\zeta\in\T\setminus\{\zeta_1,\ldots,\zeta_N\}$, we have
$\operatorname{Re}(S_N(\zeta)+cU_N(\zeta))>0$, so both symbol values
lie in $\D$. This proves \eqref{eq:sub-Hilbert-boundary-contact}.
\end{proof}

\begin{lemma}
\label{lem:sub-Hilbert-contact}
For $N\ge2$, put
$z_n(y)=\zeta_ne^{iy/N}$, $1\le n\le N$.
All estimates below are uniform in $1\le n\le N$ and $0<\varepsilon\le1/4$.

\begin{enumerate}
\item[(i)]
As $y\to0$,
\begin{equation}
 \begin{aligned}
 \varphi_N^*(z_n(y))
 &=1+iy-\frac{1+\beta_n}{2}y^2
   +O_N(|y|^3),\\
 \psi_N^*(z_n(y))-\varphi_N^*(z_n(y))
 &=-\frac{\varepsilon\beta_n}{2}y^2
   +O_N(\varepsilon|y|^3).
 \end{aligned}
 \label{eq:sub-Hilbert-symbol-expansions}
\end{equation}

\item[(ii)]
There exists $\delta_N\in(0,1)$, depending
only on $N$, such that for $0<|y|<\delta_N$,
\[
 \begin{gathered}
 1-|\varphi_N^*(z_n(y))|
 \asymp\beta_ny^2,\qquad
 1-|\psi_N^*(z_n(y))|
 \asymp\beta_ny^2,\\
 |\varphi_N^*(z_n(y))-\psi_N^*(z_n(y))|
 \asymp\varepsilon\beta_ny^2.
 \end{gathered}
\]
The implicit constants are absolute.

\item[(iii)]
For $0<|y|<\delta_N$,
\[
 |\arg\varphi_N^*(z_n(y))-y|
 +|\arg\psi_N^*(z_n(y))-y|
 \le\beta_ny^2,
\]
where $\arg$ denotes the principal argument.
For this choice of $\delta_N$, put
\[
 A_n=\{z_n(y):|y|<\delta_N\},
 \qquad 1\le n\le N.
\]
Then $A_1,\ldots,A_N$ are pairwise disjoint, and
$dm(z_n(y))=dy/(2\pi N)$ on each arc.
\end{enumerate}
\end{lemma}

\begin{proof}
Fix $1\le n\le N$, and put $a(y)=1-e^{iy}$ and
$V_n(y)=U_N(z_n(y))$. For $1\le c\le5/4$, set
\[
 F_c(y)=e^{iy}+\frac{cV_n(y)a(y)^2}{2+cV_n(y)a(y)}.
\]
By the formula in the proof of Lemma~\ref{lem:sub-Hilbert-symbols},
$F_1(y)=\varphi_N^*(z_n(y))$ and
$F_{1+\varepsilon}(y)=\psi_N^*(z_n(y))$, also at $y=0$ by continuity.
Since $U_N$ is analytic in a neighborhood of $\overline\D$,
$V_n(y)=\beta_n+O_N(|y|)$; also $a(y)=-iy+O(y^2)$. Thus
\[
 F_c(y)=e^{iy}-\frac{c\beta_n}{2}y^2+O_N(|y|^3),
 \qquad 1\le c\le5/4.
\]
To retain the factor $\varepsilon$ in the remainder, use the exact
identity
\[
 F_{1+\varepsilon}(y)-F_1(y)
 =\frac{2\varepsilon V_n(y)a(y)^2}
 {(2+V_n(y)a(y))(2+(1+\varepsilon)V_n(y)a(y))}
 =-\frac{\varepsilon\beta_n}{2}y^2+O_N(\varepsilon|y|^3).
\]
This proves \eqref{eq:sub-Hilbert-symbol-expansions}. All the
remainders are uniform in $n$ and $c\in[1,5/4]$ (and in
$0<\varepsilon\le1/4$ for the difference), since the denominators
are bounded away from zero for $|y|$ sufficiently small depending
only on $N$.

For \textup{(ii)} and \textup{(iii)}, use
$e^{-iy}F_c(y)=1-c\beta_n y^2/2+O_N(|y|^3)$. In particular,
\[
 \begin{aligned}
 1-|F_c(y)|&=\frac{c\beta_n}{2}y^2+O_N(|y|^3),\\
 |F_{1+\varepsilon}(y)-F_1(y)|
 &=\frac{\varepsilon\beta_n}{2}y^2+O_N(\varepsilon|y|^3).
 \end{aligned}
\]
Choose $C_N\ge1$ to bound the constants in all three remainders
above, including that of $e^{-iy}F_c(y)$, for $|y|$ in a fixed
neighborhood of zero. As $\beta_n\ge\beta_N$, choose $\delta_N\in(0,1)$
in that neighborhood so that $C_N\delta_N\le\beta_N/8$.
It follows that
\[
 \begin{aligned}
 \frac38\beta_ny^2
 &\le1-|F_c(y)|\le\frac34\beta_ny^2,\\
 \frac38\varepsilon\beta_ny^2
 &\le|F_{1+\varepsilon}(y)-F_1(y)|
 \le\frac58\varepsilon\beta_ny^2
 \end{aligned}
\]
for $0<|y|<\delta_N$.

To estimate the arguments in \textup{(iii)}, use the same $\delta_N$.
Then $\operatorname{Re}(e^{-iy}F_c(y))\ge1/2$ and
$|\operatorname{Im}(e^{-iy}F_c(y))|\le C_N|y|^3$.
Since $|y|<1$ and $\arg(e^{-iy}F_c(y))\in(-\pi/2,\pi/2)$,
the principal arguments satisfy $|\arg F_c(y)-y|\le2C_N|y|^3$.
Summing for $c=1,1+\varepsilon$ gives the bound
$4C_N|y|^3\le\beta_ny^2$ in \textup{(iii)}. The arcs $A_n$ are disjoint
because the angular separation of their centers is at least $2\pi/N$
and $|y|/N<\pi/N$ on each arc. The parameter $y/N$ then gives
$dm(z_n(y))=dy/(2\pi N)$.
\end{proof}

\begin{lemma}
\label{lem:sub-Hilbert-counting}
For $1<p<2$,
\[
 \limsup_{|a|\to1^-}
 \frac{\Dmass_p^{\varphi_N,\psi_N}(a)}
      {1-|a|^2}
 \asymp_p\frac{\varepsilon^p}{N}.
\]
\end{lemma}

\begin{proof}
Fix $N$ and $\varepsilon$, and write
$\lambda_{p,0}
=\lambda_{p,0}^{\varphi_N,\psi_N}$.
By Proposition~\ref{prop:uniform-kernel-lambda}
with $s=0$, $t=1$, and
\eqref{eq:exact-mobius-limsup},
it suffices to prove
\begin{equation}
 \limsup_{|a|\to1^-}
 \frac{\lambda_{p,0}(a)}{1-|a|}
 \asymp_p\frac{\varepsilon^p}{N}.
 \label{eq:sub-Hilbert-lambda}
\end{equation}

By \eqref{eq:sub-Hilbert-boundary-contact}, the only point
of the compact set $\varphi_N(\T)\cup\psi_N(\T)$ on $\T$ is $1$.
If $|a_j|\to1$ and $\lambda_{p,0}(a_j)>0$, there is
$u_j\in(\varphi_N(\T)\cup\psi_N(\T))\cap Q_0(a_j)$.
Then $|u_j-a_j|<2(1-|a_j|)$, so $u_j\to1$ and $a_j\to1$.
It therefore suffices to estimate $\lambda_{p,0}(a)$ as $a\to1$.

For the upper estimate, write $a=(1-h)e^{i\tau}$. On
$\T\setminus\bigcup_{n=1}^N A_n$ both symbols have modulus at most
$r_{N,\varepsilon}<1$ by Lemmas~\ref{lem:sub-Hilbert-symbols}
and~\ref{lem:sub-Hilbert-contact}. Since $|w|>1-3h$ for $w\in Q_0(a)$,
the integrals defining $\lambda_{p,0}(a)$ are supported on
$\bigcup_{n=1}^N A_n$ whenever $3h<1-r_{N,\varepsilon}$.
On $A_n$, put $u=\varphi_N^*(z_n(y))$ and $v=\psi_N^*(z_n(y))$.
If either value belongs to $Q_0(a)$, denote it by $w$.
Since $|e^{-i\tau}w-(1-h)|<2h$, we have
\[
 1-|w|<3h,\quad
 \operatorname{Re}(e^{-i\tau}w)>1-3h,\quad
 |\operatorname{Im}(e^{-i\tau}w)|<2h.
\]
As $a\to1$, both $\tau$ and $\arg w$ tend to zero, so
$|\arg w-\tau|\le 2h/(1-3h)\le4h$ for sufficiently small $h$.
By Lemma~\ref{lem:sub-Hilbert-contact},
$1-|w|\ge 3\beta_ny^2/8$ and
$|\arg w-y|\le\beta_ny^2$. Hence
\[
 \beta_ny^2<8h,\qquad
 |y-\tau|\le|\arg w-\tau|+|\arg w-y|
 <12h.
\]
Put $X=(|\tau|+h)^2/h$. Since
$|\tau|+h\le|y|+13h$, $\beta_n\le1/4$,
and $h<1/6$ for all sufficiently small $h$,
\[
 \beta_nX
 \le\frac{2\beta_ny^2}{h}+338\beta_nh
 <16+\frac{338h}{4}<32.
\]
Since $|y|\le|\tau|+12h$, Lemma~\ref{lem:sub-Hilbert-contact} gives
$|u-v|\lesssim\varepsilon\beta_ny^2
\lesssim\varepsilon\beta_n(|\tau|+h)^2$.
With $|1-\overline aw|\ge h$ for $w\in\overline\D$, we obtain
\[
 \left|\frac{u-v}{1-\overline av}\right|^p
 +\left|\frac{u-v}{1-\overline au}\right|^p
 \lesssim_p\varepsilon^p(\beta_nX)^p.
\]
Using $dm(z_n(y))=dy/(2\pi N)$ and the necessary conditions
$|y-\tau|<12h$, $\beta_nX<32$ for a nonzero contribution, we obtain
\[
 \lambda_{p,0}(a)\lesssim_p\frac{\varepsilon^ph}{N}
 \sum_{\substack{1\le n\le N\\ \beta_nX<32}}(\beta_nX)^p.
\]
If the sum is nonempty and $n_0$ is its smallest index, it is at most
$(\beta_{n_0}X)^p\sum_{j=0}^{N-n_0}2^{-jp}\le32^p/(1-2^{-p})$.
Thus
\[
 \limsup_{|a|\to1^-}\frac{\lambda_{p,0}(a)}{1-|a|}
 \lesssim_p\frac{\varepsilon^p}{N}.
\]

For the lower estimate, choose $\tau_j\to0^+$ and put
$h_j=\beta_1\tau_j^2/2$ and $a_j=(1-h_j)e^{i\tau_j}$.
For $z=z_1(y)$ with $|y-\tau_j|\le h_j/8$, we have
$y=\tau_j+O(\tau_j^2)$ and $0<y<\delta_N$ for sufficiently large $j$.
By \eqref{eq:sub-Hilbert-symbol-expansions},
\[
 \varphi_N^*(z)=e^{iy}-\frac{\beta_1y^2}{2}+O_N(y^3),
 \qquad
 \psi_N^*(z)-\varphi_N^*(z)
 =-\frac{\varepsilon\beta_1y^2}{2}
  +O_N(\varepsilon y^3).
\]
Here $e^{i(y-\tau_j)}=1+i(y-\tau_j)+O(\tau_j^4)$ and
$e^{-i\tau_j}y^2=\tau_j^2+O(\tau_j^3)$. Since
$e^{-i\tau_j}a_j=1-h_j$ and $h_j=\beta_1\tau_j^2/2$, we have
\[
 \begin{aligned}
 e^{-i\tau_j}(\varphi_N^*(z)-a_j)
 &=i(y-\tau_j)+O_N(\tau_j^3),\\
 e^{-i\tau_j}(\psi_N^*(z)-\varphi_N^*(z))
 &=-\varepsilon h_j+O_N(\varepsilon\tau_j^3).
 \end{aligned}
\]
These estimates hold uniformly for
$|y-\tau_j|\le h_j/8$
and $0<\varepsilon\le1/4$.

Since $\tau_j^3/h_j=2\tau_j/\beta_1\to0$, for all sufficiently large
$j$ the two remainders are bounded by $h_j/16$ and $\varepsilon h_j/8$,
respectively, uniformly in $\varepsilon$. Thus, for $|y-\tau_j|\le h_j/8$,
\[
 \begin{aligned}
 |\varphi_N^*(z)-a_j|
 &\le\frac{h_j}{8}+\frac{h_j}{16}=\frac{3h_j}{16},\\
 |\psi_N^*(z)-a_j|
 &\le\left(\frac3{16}+\frac{9\varepsilon}{8}\right)h_j
 \le\frac{15h_j}{32},\\
 |\varphi_N^*(z)-\psi_N^*(z)|
 &\ge\frac{7\varepsilon h_j}{8}.
 \end{aligned}
\]
The first two bounds put both symbol values in $Q_0(a_j)$, since
$h_j/2<2(1-|a_j|)$. Also,
\[
 |1-\overline{a_j}\psi_N^*(z)|
 \le1-|a_j|^2+|a_j-\psi_N^*(z)|
 \le4h_j.
\]
Using $|\varphi_N^*(z)-\psi_N^*(z)|\ge\varepsilon h_j/2$ and
$dm(z_1(y))=dy/(2\pi N)$ in the first integral defining
$\lambda_{p,0}(a_j)$ gives
\[
 \begin{aligned}
 \frac{\lambda_{p,0}(a_j)}{h_j}
 &\ge\frac1{2\pi Nh_j}
 \int_{\tau_j-h_j/8}^{\tau_j+h_j/8}
 \left|
 \frac{\varphi_N^*(z_1(y))
       -\psi_N^*(z_1(y))}
      {1-\overline{a_j}\psi_N^*(z_1(y))}
 \right|^p\,dy\\
 &\ge\frac1{8\pi N}
 \left(\frac{\varepsilon}{8}\right)^p.
 \end{aligned}
\]
Since $|a_j|\to1$, this is the lower estimate in \eqref{eq:sub-Hilbert-lambda}, which completes the proof.
\end{proof}

\begin{proof}[Proof of Theorem~\ref{thm:sub-Hilbert-failure}]
For the lower bound, we transfer compact approximations to $T_N$
to $L^p(m)$ by means of the Poisson extension.
Both $\varphi_N^*$ and $\psi_N^*$ take values in
$\D$ off $\{\zeta_1,\ldots,\zeta_N\}$. For $u\in L^p(m)$, write
$\mathcal Pu$ for its Poisson extension and define
\[
 \mathcal H_Nu(\zeta)
 =\mathcal Pu(\varphi_N^*(\zeta))
  -\mathcal Pu(\psi_N^*(\zeta)),
 \qquad \text{a.e. }\zeta\in\T.
\]
Let $P_+$ be the Riesz projection on $L^p(m)$ and $P_-=I-P_+$.
Identify functions in $H^p$ with
their boundary functions when applying these projections, and write
$J_0:H^p\hookrightarrow L^p(m)$ for the boundary embedding.
For $f=P_+u$ and $g=\overline{P_-u}$, the Poisson decomposition
$\mathcal Pu=f+\overline g$ in $\D$ gives
\[
 \mathcal H_Nu=J_0T_N(P_+u)+\overline{J_0T_N(\overline{P_-u})}.
\]
In particular, $\mathcal H_N$ is bounded on $L^p(m)$. For a compact
operator $K:H^p\to H^p$, put
\[
 \widetilde Ku=J_0K(P_+u)+\overline{J_0K(\overline{P_-u})}.
\]
The second term is complex linear and compact, being the composition
of $K$ with bounded conjugate-linear maps on either side. The first
term is also compact. Subtracting these formulas and using the
isometry of $J_0$ yields
\begin{equation}
 \|\mathcal H_N-\widetilde K\|_{L^p\to L^p}
 \le(\|P_+\|+\|P_-\|)\|T_N-K\|_{H^p\to H^p}.
 \label{eq:sub-Hilbert-Poisson-comparison}
\end{equation}

Fix $R=8$ and, for $j\ge1$, set $\tau_j=2^{-j}$, $\eta_j=\tau_j^2$,
and $B_j=\{e^{i(\tau_j+\eta_js)}:|s|\le R\}$. For $1\le k\le N$, define
\[
 u_{j,k}(e^{i(\tau_j+\eta_js)})=\eta_j^{-1/p}e^{iM_ks},
 \qquad |s|\le R,
\]
and set $u_{j,k}=0$ on $B_j^c$. For $\omega=(\omega_1,\ldots,\omega_N)
\in\{-1,1\}^N$, put $u_{j,\omega}=\sum_{k=1}^N\omega_ku_{j,k}$ and write
$\mathbb E_\omega F(\omega)=2^{-N}\sum_{\omega\in\{-1,1\}^N}F(\omega)$.
As $dm(e^{i(\tau_j+\eta_js)})=\eta_j\,ds/(2\pi)$, we have
$\|u_{j,k}\|_p^p=R/\pi$. The identity
$\mathbb E_\omega(\omega_k\omega_\ell)=\delta_{k\ell}$ gives
\[
 \mathbb E_\omega\left|\sum_{k=1}^N\omega_ke^{iM_ks}\right|^2
 =\sum_{k=1}^N|e^{iM_ks}|^2=N.
\]
Since $p/2<1$, Jensen's inequality yields
\begin{equation}
 \mathbb E_\omega\|u_{j,\omega}\|_p^p
 =\frac1{2\pi}\int_{-R}^R
   \mathbb E_\omega
   \left|\sum_{k=1}^N
     \omega_ke^{iM_ks}\right|^p\,ds
      \le\frac R\pi N^{p/2}.
 \label{eq:sub-Hilbert-input-norm}
\end{equation}

We estimate $\mathcal H_Nu_{j,\omega}$ on the arcs
$E_{j,n}=\{z_n(\tau_j+\eta_jt):|t|\le1\}$, $1\le n\le N$.
We keep $N$ and $\varepsilon$ fixed as $j\to\infty$. Since
$|\tau_j+\eta_jt|\le\tau_j+\eta_j<\delta_N$ for all sufficiently large $j$,
the arcs $E_{j,n}$ lie in the disjoint arcs $A_n$ of
Lemma~\ref{lem:sub-Hilbert-contact}. For $z=z_n(y)$ with
$y=\tau_j+\eta_jt$ and $|t|\le1$,
\eqref{eq:sub-Hilbert-symbol-expansions} gives
\[
 \varphi_N^*(z)=e^{iy}-\frac{\beta_n y^2}{2}+O_N(y^3),
 \qquad
 \psi_N^*(z)-\varphi_N^*(z)
 =-\frac{\varepsilon\beta_n y^2}{2}
  +O_N(\varepsilon y^3).
\]
Since $\eta_j=\tau_j^2$, we have
\[
 e^{i(y-\tau_j)}=1+i\eta_jt+O(\tau_j^4),
 \qquad
 e^{-i\tau_j}y^2=\eta_j+O(\tau_j^3).
\]
Consequently,
\begin{equation}
 \begin{aligned}
 e^{-i\tau_j}\varphi_N^*(z)
 &=1+\eta_j(it-\beta_n/2)
   +O_N(\tau_j^3),\\
 e^{-i\tau_j}\psi_N^*(z)
 &=1+\eta_j(it-(1+\varepsilon)\beta_n/2)
   +O_N(\tau_j^3).
 \end{aligned}
 \label{eq:sub-Hilbert-scaled-endpoints}
\end{equation}
The remainders are uniform for
$1\le n\le N$, $|t|\le1$, and
$0<\varepsilon\le1/4$.

For $z=z_n(\tau_j+\eta_jt)$ with $|t|\le1$ and $1\le n,k\le N$, put
$H_{j,n,k}(t)=\eta_j^{1/p}\mathcal H_Nu_{j,k}(z)$.
To compute the limits of these values, let $v$ equal
$\varphi_N^*(z)$ or $\psi_N^*(z)$ and put $\alpha=\beta_n/2$ or
$\alpha=(1+\varepsilon)\beta_n/2$, respectively. Then
\eqref{eq:sub-Hilbert-scaled-endpoints} gives
$e^{-i\tau_j}v=1+\eta_j(it-\alpha)+O_N(\tau_j^3)$.
With $e^{i\eta_js}=1+i\eta_js+O(\eta_j^2)$ for $|s|\le R$,
this yields the numerator and denominator expansions
\[
 \begin{aligned}
 1-|v|^2&=2\alpha\eta_j+O_N(\tau_j^3),\\
 e^{-i\tau_j}(e^{i(\tau_j+\eta_js)}-v)
 &=\eta_j\bigl(\alpha+i(s-t)\bigr)+O_N(\tau_j^3).
 \end{aligned}
\]
The estimates are uniform for $1\le n\le N$, $|t|\le1$, $|s|\le R$,
and $0<\varepsilon\le1/4$. Put $P_\alpha(x)=\alpha/(\pi(\alpha^2+x^2))$.
Since $\eta_j=\tau_j^2$ and $\alpha\ge\beta_N/2>0$, we obtain
\[
 \begin{aligned}
 \frac{\eta_j}{2\pi}
 \frac{1-|v|^2}
 {|e^{i(\tau_j+\eta_js)}-v|^2}
 &=\frac1{2\pi}
 \frac{2\alpha+O_N(\tau_j)}
 {|\alpha+i(s-t)+O_N(\tau_j)|^2}\\
 &=P_\alpha(t-s)+O_N(\tau_j),
 \end{aligned}
\]
uniformly for $1\le n\le N$, $|t|\le1$, and $|s|\le R$.
By the definition of $u_{j,k}$,
\[
 \eta_j^{1/p}\mathcal Pu_{j,k}(v)
 =\int_{-R}^R
 \frac{\eta_j}{2\pi}
 \frac{1-|v|^2}
 {|e^{i(\tau_j+\eta_js)}-v|^2}
 e^{iM_ks}\,ds.
\]
For $1\le n\le N$, put
\[
 D_n(t)
 =\int_{-R}^R
 \bigl(P_{\beta_n/2}(t-s)
       -P_{(1+\varepsilon)\beta_n/2}(t-s)\bigr)
 e^{iM_ns}\,ds.
\]
Since $|e^{iM_ns}|=1$, the uniform
Poisson kernel estimate gives
\begin{equation}
 H_{j,n,n}(t)=D_n(t)+O_N(\tau_j),
 \label{eq:sub-Hilbert-poisson-limit}
\end{equation}
uniformly for $1\le n\le N$
and $|t|\le1$, with $N$ fixed.

To bound $|D_n(t)|$ from below uniformly in $N$ and $\varepsilon$,
first integrate over $\mathbb R$. Using
$\widehat{P_\alpha}(\xi)=\int_{\mathbb R}P_\alpha(x)e^{-i\xi x}\,dx
=e^{-\alpha|\xi|}$, change variables $x=t-s$ and apply $M_n\beta_n=1$
to get
\[
 \begin{aligned}
 &\int_{\mathbb R}
 \bigl(P_{\beta_n/2}(t-s)
       -P_{(1+\varepsilon)\beta_n/2}(t-s)\bigr)
 e^{iM_ns}\,ds\\
 \quad=&e^{iM_nt}
 \left(e^{-\beta_nM_n/2}
       -e^{-(1+\varepsilon)\beta_nM_n/2}\right)\\
 \quad=&e^{iM_nt}e^{-1/2}
       (1-e^{-\varepsilon/2}).
 \end{aligned}
\]
For $x\ne0$, direct differentiation gives
$|\partial_\alpha P_\alpha(x)|\le1/(\pi x^2)$.
By the mean value theorem and
$\int_{|s|>R}|t-s|^{-2}\,ds
\le2/(R-1)$ for $|t|\le1$, we obtain
\[
 \begin{aligned}
 &\int_{|s|>R}
 \bigl|P_{\beta_n/2}(t-s)
       -P_{(1+\varepsilon)\beta_n/2}(t-s)\bigr|\,ds\\
 \quad\le&\frac{\varepsilon\beta_n}{2\pi}
       \int_{|s|>R}\frac{ds}{|t-s|^2}\\
\quad\le &\frac{\varepsilon\beta_n}{\pi(R-1)}
       \le\frac{\varepsilon}{28\pi},
 \end{aligned}
\]
where $R=8$ and $\beta_n\le1/4$.
Since $1-e^{-x}\ge xe^{-x}$ for $x\ge0$
and $0<\varepsilon\le1/4$, it follows that
\begin{equation}
 \begin{aligned}
 |D_n(t)|
 &\ge e^{-1/2}(1-e^{-\varepsilon/2})
       -\frac{\varepsilon}{28\pi}\\
 &\ge\left(\frac12e^{-5/8}
            -\frac1{28\pi}\right)\varepsilon
 \ge\frac{\varepsilon}{5},
 \end{aligned}
 \label{eq:sub-Hilbert-diagonal-gap}
\end{equation}
for $1\le n\le N$ and $|t|\le1$.

For the output norm, fix $j,n,t$ and the signs $\omega_k$ with
$k\ne n$. Put $S=\sum_{k\ne n}\omega_kH_{j,n,k}(t)$ and
$H=H_{j,n,n}(t)$. Convexity gives
$(|S+H|^p+|S-H|^p)/2\ge|H|^p$. Averaging first over $\omega_n=\pm1$
and then over the remaining signs gives
\begin{equation}
 \mathbb E_\omega
 \left|\sum_{k=1}^N
 \omega_kH_{j,n,k}(t)\right|^p
 \ge|H_{j,n,n}(t)|^p.
 \label{eq:sub-Hilbert-sign-average}
\end{equation}
On $E_{j,n}$, write $z=z_n(\tau_j+\eta_jt)$. Then
\[
 dm(z)=\frac{\eta_j}{2\pi N}\,dt
 \qquad\text{and}\qquad
 \mathcal H_Nu_{j,\omega}(z)=\eta_j^{-1/p}
 \sum_{k=1}^N\omega_kH_{j,n,k}(t).
\]
Since the arcs are disjoint, integrating
\eqref{eq:sub-Hilbert-sign-average} gives
\[
 \begin{aligned}
 \mathbb E_\omega
 \|\mathcal H_Nu_{j,\omega}\|_p^p
 &\ge\frac1{2\pi N}
 \sum_{n=1}^N\int_{-1}^1
 \mathbb E_\omega
 \left|\sum_{k=1}^N
 \omega_kH_{j,n,k}(t)\right|^p\,dt\\
 &\ge\frac1{2\pi N}
 \sum_{n=1}^N
 \int_{-1}^1|H_{j,n,n}(t)|^p\,dt.
 \end{aligned}
\]
With $N$ and $\varepsilon$ fixed, \eqref{eq:sub-Hilbert-poisson-limit}
gives $H_{j,n,n}\to D_n$ uniformly on $[-1,1]$ as $j\to\infty$.
Together with \eqref{eq:sub-Hilbert-diagonal-gap}, this gives
\begin{equation}
 \begin{aligned}
 \liminf_{j\to\infty}
 \mathbb E_\omega
 \|\mathcal H_Nu_{j,\omega}\|_p^p
  \ge\frac1{2\pi N}
 \sum_{n=1}^N
 \int_{-1}^1|D_n(t)|^p\,dt \ge\frac1\pi
 \left(\frac{\varepsilon}{5}\right)^p.
 \end{aligned}
 \label{eq:sub-Hilbert-averaged-lower}
\end{equation}

To pass to the essential norm, first note that $m(B_j)=R\eta_j/\pi\to0$
and $\|u_{j,\omega}\|_p\le N(R/\pi)^{1/p}$. H\"older's inequality gives
\[
 \left|\int_\T u_{j,\omega}\overline v\,dm\right|
 \le N(R/\pi)^{1/p}\|\mathbf1_{B_j}v\|_{p'}
 \longrightarrow0\qquad(j\to\infty)
\]
for every $v\in L^{p'}(m)$, where $p'=p/(p-1)$. The limit follows
from the absolute continuity of the integral of $|v|^{p'}$.
Thus $u_{j,\omega}\rightharpoonup0$ in $L^p(m)$ for each $\omega$.

For a compact $K:H^p\to H^p$, compactness of $\widetilde K$ gives
$\|\widetilde Ku_{j,\omega}\|_p\to0$ for each fixed $\omega$.
Since $N$ is fixed, the $2^N$ sign choices give
\[
 \bigl(\mathbb E_\omega\|\widetilde Ku_{j,\omega}\|_p^p\bigr)^{1/p}
 \le\max_\omega\|\widetilde Ku_{j,\omega}\|_p
 \longrightarrow0\qquad(j\to\infty).
\]
Minkowski's inequality for the finite average gives
\[
 \begin{aligned}
 \bigl(\mathbb E_\omega
 \|\mathcal H_Nu_{j,\omega}\|_p^p\bigr)^{1/p}
  \le\|\mathcal H_N-\widetilde K\|
 \bigl(\mathbb E_\omega
 \|u_{j,\omega}\|_p^p\bigr)^{1/p}\quad+
 \bigl(\mathbb E_\omega
 \|\widetilde Ku_{j,\omega}\|_p^p\bigr)^{1/p}.
 \end{aligned}
\]
Letting $j\to\infty$ in this inequality and using
\eqref{eq:sub-Hilbert-input-norm} and
\eqref{eq:sub-Hilbert-averaged-lower}, we obtain
\[
 \begin{aligned}
 \frac{\varepsilon}{5\pi^{1/p}}
 &\le\|\mathcal H_N-\widetilde K\|
       \left(\frac R\pi\right)^{1/p}N^{1/2}\\
 &\le(\|P_+\|+\|P_-\|)
       \|T_N-K\|_{H^p\to H^p}
       \left(\frac R\pi\right)^{1/p}N^{1/2},
 \end{aligned}
\]
where the second inequality follows from
\eqref{eq:sub-Hilbert-Poisson-comparison}.
Since $K$ was arbitrary and $R=8$, taking the infimum
over compact $K$ gives
\[
 \|T_N\|_{e,H^p}^p
 \ge\frac{\varepsilon^p}
 {8\cdot5^p(\|P_+\|+\|P_-\|)^pN^{p/2}}
 \gtrsim_p\frac{\varepsilon^p}{N^{p/2}}.
\]

By Lemma~\ref{lem:sub-Hilbert-counting},
$\limsup_{|a|\to1^-}\Dmass_p^{\varphi_N,\psi_N}(a)/(1-|a|^2)
\asymp_p\varepsilon^p/N$. Hence
\[
 \frac{\|T_N\|_{e,H^p}^p}
 {\displaystyle\limsup_{|a|\to1^-}
  \frac{\Dmass_p^{\varphi_N,\psi_N}(a)}
       {1-|a|^2}}
 \gtrsim_p N^{1-p/2}\longrightarrow\infty,
\]
since $1<p<2$.
\end{proof}

\section{Joint Nevanlinna counting and compactness}
\label{sec:averaged-counting}

We compare the disk averages in Theorem~\ref{thm:intro-compactness}
\textup{(iii)} with a weighted integral over $\D$.

\begin{theorem}
\label{thm:averaged-counting}
Let $0<p<\infty$. The following conditions are equivalent:
\begin{enumerate}[label=\textup{(\roman*)},itemsep=2pt,topsep=3pt]
\item $C_\varphi-C_\psi$ is compact on $H^p$;
\item for some $q>0$ and $r\in(0,1)$ (equivalently, for every such $q,r$),
\[
 \frac1{A(\Delta(a,r))}\int_{\Delta(a,r)}
 \frac{\mathcal F_q^{\varphi,\psi}(w)}{\log(1/|w|)}\,dA(w)
 \longrightarrow0\qquad (|a|\to1^-);
\]
\item for some $q>0$, equivalently for every $q>0$,
\[
 (1-|a|^2)\int_\D
 \frac{\mathcal F_q^{\varphi,\psi}(w)}{|1-\overline a w|^4}\,dA(w)
 \longrightarrow0\qquad (|a|\to1^-).
\]
\end{enumerate}
\end{theorem}

In this section, write $\mathcal F_q=\mathcal F_q^{\varphi,\psi}$
for $q>0$ and put $\mathcal F_0(w)=N_\varphi(w)+N_\psi(w)$
for $w\in\D$. For $q\ge0$ and $a\in\D$, set
\[
 E_q(a)=(1-|a|^2)\int_\D
 \frac{\mathcal F_q(w)}{|1-\overline a w|^4}\,dA(w).
\]
The weighted area formula
\cite[Theorem~2.32]{CowenMacCluer1995} gives, for any nonnegative
measurable $b$,
\begin{equation}
 \int_\D b(w)\mathcal F_q(w)\,dA(w)
 =\sum_{\chi=\varphi,\psi}\int_\D
 b(\chi(z))\rho(z)^q|\chi'(z)|^2
 \log\frac1{|z|}\,dA(z).
 \label{eq:avg-area}
\end{equation}
Here $q\ge0$, $\rho^0=1$, and a constant symbol contributes zero to
both sides of \eqref{eq:avg-area}. In particular, $\mathcal F_q$ is
measurable, and Lemma~\ref{lem:HSN} gives
$\int_\D\mathcal F_q\,dA\le\int_\D(N_\varphi+N_\psi)\,dA\le1$.
Taking $q=2$ and $b(w)=|1-\overline a w|^{-4}$ gives
\begin{equation}
 E_2(a)=(1-|a|^2)\sum_{\chi=\varphi,\psi}\int_\D
 \frac{\rho(z)^2|\chi'(z)|^2}{|1-\overline a\chi(z)|^4}
 \log\frac1{|z|}\,dA(z).
 \label{eq:E2-area}
\end{equation}

In \cite[Proposition~3.3]{GNS2026}, an $H^4$ estimate for the
M\"obius difference is combined with an $H^{4/3}$ bound to prove
kernel decay. Here we use the fourth moment and a weak $L^1$
bound to obtain a quantitative estimate in terms of $E_2(a)$.

\begin{lemma}
\label{lem:averaged-kernel-decay}
Let $\delta_a=1-|a|^2$ and
$G_a=\sigma_a\circ\varphi-\sigma_a\circ\psi$. Then
\[
 \frac{\norm{G_a}_{H^2}^2}{\delta_a}
 \le C_{\varphi,\psi}\bigl(E_2(a)+\delta_a^3\bigr)^{1/3},
 \qquad a\in\D,
\]
where $C_{\varphi,\psi}$ depends only on $\varphi(0)$ and $\psi(0)$.
\end{lemma}

\begin{proof}
We first prove the weak-type estimate
\begin{equation}
 m\{|G_a^*|>t\}\le C_{\varphi,\psi}\delta_a/t,
 \qquad t>0.
 \label{eq:avg-weak-bound}
\end{equation}
For a self-map $\chi$ and $u\ge1/8$, we have
$m\{|1-\overline a\chi^*|<u\}\le1\le8u$.
If $0<u<1/8$ and $\{|1-\overline a\chi^*|<u\}$ is nonempty,
then $|a|>1-u$. Put $b=(1-2u)a/|a|$. On that set,
$|1-\overline b\chi^*|<3u$ and $1-|b|^2\ge3u$. Hence
\[
 \operatorname{Re}\frac{1+\overline b\chi^*}{1-\overline b\chi^*}
 =\frac{1-|b\chi^*|^2}{|1-\overline b\chi^*|^2}
 \ge\frac1{3u}.
\]
Integrating and using the harmonic mean value at the origin gives
\[
 m\{|1-\overline a\chi^*|<u\}
 \le\frac{3u(1+|\chi(0)|)}{1-|\chi(0)|}.
\]
Together with the estimate for $u\ge1/8$, this bounds the measure
by $C_{\chi(0)}u$ for all $u>0$. Now
\[
 G_a=-\delta_a\left(
 \frac{\varphi}{1-\overline a\varphi}
 -\frac{\psi}{1-\overline a\psi}\right).
\]
Thus $\{|G_a^*|>t\}$ is contained in the union of the two sets
$\{|1-\overline a\chi^*|<2\delta_a/t\}$ for $\chi=\varphi,\psi$.
Applying the measure estimate to these sets proves
\eqref{eq:avg-weak-bound}.

We next bound $\norm{G_a}_{H^4}^4$ by a constant times
$\delta_a E_2(a)+\delta_a^4$. The pseudohyperbolic distance is
invariant under $\sigma_a$, and $|u-v|\le2d(u,v)$ for $u,v\in\D$.
Thus $|G_a|\le2\rho$, and differentiation gives
\[
 |G_a'|^2\le2\delta_a^2\sum_{\chi=\varphi,\psi}
 \frac{|\chi'|^2}{|1-\overline a\chi|^4}.
\]
Applying \eqref{eq:HSN} to $G_a^2$ and using the area formula gives
\[
 \norm{G_a}_{H^4}^4=|G_a(0)|^4
 +8\int_\D |G_a|^2|G_a'|^2\log\frac1{|z|}\,dA(z).
\]
The formula for $G_a$ gives $|G_a(0)|\lesssim_{\varphi,\psi}\delta_a$.
Using $|G_a|\le2\rho$, the derivative estimate and \eqref{eq:E2-area}
in the integral, we obtain
\[
 \norm{G_a}_{H^4}^4
 \le |G_a(0)|^4+64\delta_a E_2(a)
 \le C_0\delta_a^4+64\delta_a E_2(a).
\]

To estimate $\norm{G_a}_{H^2}^2$, split the boundary integral at
height $s>0$. By \eqref{eq:avg-weak-bound} and the layer-cake formula,
\[
 \int_\T\min\{|G_a^*|^2,s^2\}\,dm
 \le2C_{\varphi,\psi}\delta_as
 \qquad(s>0).
\]
On $\{|G_a^*|>s\}$, we use $|G_a^*|^2\le s^{-2}|G_a^*|^4$.
Together with the bound for $\norm{G_a}_{H^4}^4$, this gives
\[
 \frac{\norm{G_a}_{H^2}^2}{\delta_a}
 \le2C_{\varphi,\psi}s
 +s^{-2}\bigl(C_0\delta_a^3+64E_2(a)\bigr).
\]
Taking $s=(E_2(a)+\delta_a^3)^{1/3}$ proves the lemma.
\end{proof}

\begin{proof}[Proof of Theorem~\ref{thm:averaged-counting}]
Fix $q>0$ and $0<r<1$. We first show that the vanishing condition
in \textup{(ii)} is equivalent to $E_q(a)\to0$ in \textup{(iii)}.
By \cite[Theorem~8]{HuLvZhu2016}, for a finite positive measure
$\nu$ on $\D$,
\begin{equation}
 \frac{\nu(\Delta(a,r))}{(1-|a|^2)^3}\longrightarrow0
 \quad\Longleftrightarrow\quad
 (1-|a|^2)\int_\D\frac{d\nu(w)}{|1-\overline a w|^4}
 \longrightarrow0\qquad(|a|\to1^-).
 \label{eq:avg-local-kernel}
\end{equation}
Take $d\nu=\mathcal F_q\,dA$ in \eqref{eq:avg-local-kernel}.
For $|a|$ sufficiently close to $1$,
\[
 A(\Delta(a,r))\asymp_r(1-|a|^2)^2,
 \qquad
 \log(1/|w|)\asymp_r1-|a|^2
 \quad(w\in\Delta(a,r)).
\]
Thus the average in \textup{(ii)} is comparable to
$\nu(\Delta(a,r))/(1-|a|^2)^3$. For $q=2$, the local mass
condition in \eqref{eq:avg-local-kernel} is the condition in
\cite[Theorem~1.1\textup{(c)}]{GNS2026}, since $\mathcal F_2$ is
the sum of their two counting functions.

We next show that compactness on $H^2$ is equivalent to
$E_2(a)\to0$ as $|a|\to1^-$. Put $\delta_a=1-|a|^2$.
Each symbol maps $\{|z|\le1/2\}$ into a compact subset of $\D$,
so all preimages of $\Delta(a,r)$ have modulus greater than $1/2$
for $|a|$ sufficiently close to $1$.
Since $1/4\le\log(1/|z|)/(2(1-|z|^2))\le1$ for $|z|>1/2$,
\eqref{eq:avg-area} and the definition of $\omega$ give
\begin{equation}
 \frac14\,\omega(\Delta(a,r))
 \le\int_{\Delta(a,r)}\mathcal F_2(w)\,dA(w)
 \le\omega(\Delta(a,r)).
 \label{eq:avg-omega-comparison}
\end{equation}
If $T$ is compact on $H^2$,
Proposition~\ref{prop:kernel-criterion} shows that
$\norm{T\widetilde k_{a,2,j}}_{H^2}\to0$ as $|a|\to1^-$ for
$j=1,2$. Apply Lemma~\ref{lem:two-kernel} with $\delta=r$ and
$\beta=4$. Since $\omega\le\omega+\tau^4$ and
$\delta_a\ge1-|a|$, we obtain
\[
 \frac{\omega(\Delta(a,r))}{\delta_a^3}\longrightarrow0
 \qquad(|a|\to1^-).
\]
It follows from \eqref{eq:avg-omega-comparison} and
\eqref{eq:avg-local-kernel} that $E_2(a)\to0$.

Conversely, suppose $E_2(a)\to0$ as $|a|\to1^-$. For
$G_a=\sigma_a\circ\varphi-\sigma_a\circ\psi$,
Lemma~\ref{lem:averaged-kernel-decay} gives
\[
 \norm{Tk_{a,2,1}}_{H^2}^2
 =\frac{|a|^2}{1-|a|^2}\norm{G_a}_{H^2}^2
 \le C_{\varphi,\psi}\bigl(E_2(a)+\delta_a^3\bigr)^{1/3}
 \longrightarrow0.
\]
Proposition~\ref{prop:kernel-criterion} now proves compactness on $H^2$.

We finish by showing that $E_q(a)\to0$ for one $q>0$ if and only
if it holds for all $q>0$. By \eqref{eq:avg-area},
$E_q(a)=\int_\D\rho^q\,d\eta_a$, where
\[
 d\eta_a(z)=\delta_a\sum_{\chi=\varphi,\psi}
 \frac{|\chi'(z)|^2}{|1-\overline a\chi(z)|^4}
 \log\frac1{|z|}\,dA(z).
\]
Put $f_a(w)=\delta_a^{1/2}w/(1-\overline aw)$, so
$\norm{f_a}_{H^2}=1$. The Hardy--Stein identity and
$f_a'(w)=\delta_a^{1/2}(1-\overline aw)^{-2}$ give
\[
 E_0(a)=\frac12\sum_{\chi=\varphi,\psi}
 \bigl(\norm{C_\chi f_a}_{H^2}^2-|f_a(\chi(0))|^2\bigr)
 \le\frac12\sum_{\chi=\varphi,\psi}\norm{C_\chi}_{H^2\to H^2}^2.
\]
Since $0\le\rho\le1$, H\"older's inequality yields
\[
 E_v(a)\le E_q(a)
 \le E_v(a)^{q/v}E_0(a)^{1-q/v},
 \qquad 0<q<v.
\]
This proves the equivalence for every $q>0$. By
\cite[Theorem~1.1]{DoubtsovRutsky2025}, compactness on $H^2$
is equivalent to compactness on $H^p$ for any $0<p<\infty$.
\end{proof}

\begin{proof}[Proof of Theorem~\ref{thm:intro-compactness}]
The equivalence of \textup{(i)} and \textup{(ii)} follows from
Corollary~\ref{cor:full-range}, while that of \textup{(i)} and
\textup{(iii)} follows from Theorem~\ref{thm:averaged-counting}.
\end{proof}

\begin{corollary}
\label{cor:omega-only}
Let $0<p<\infty$ and let $\varphi,\psi$ be analytic self-maps
of $\D$. Then $C_\varphi-C_\psi$ is compact on $H^p$ if and only if
\[
 \frac{\omega(\Delta(a,r))}{(1-|a|^2)^3}\longrightarrow0
 \qquad(|a|\to1^-)
\]
for some, equivalently every, $0<r<1$; equivalently, $\omega$
is a compact $1$-Bergman--Carleson measure.
\end{corollary}

\begin{proof}
Use \eqref{eq:avg-omega-comparison}, \eqref{eq:avg-local-kernel},
and Theorem~\ref{thm:averaged-counting} with $q=2$.
\end{proof}

\begin{corollary}
\label{cor:bounded-valence}
Let $\varphi,\psi$ be analytic self-maps and $0<p<\infty$.
If for some $q>0$
\[
 \mathcal F_q^{\varphi,\psi}(w)=o\bigl(\log(1/|w|)\bigr)
 \qquad(|w|\to1^-),
\]
then $C_\varphi-C_\psi$ is compact on $H^p$.
If $\varphi$ and $\psi$ have bounded valence, compactness of
$C_\varphi-C_\psi$ on $H^p$ implies this condition for every $q>0$.
\end{corollary}

\begin{proof}
Fix $0<r<1$. If $w\in\Delta(a,r)$ and $|a|>r$, then
$|w|\ge(|a|-r)/(1-r|a|)$, so $|w|\to1^-$ uniformly
on $\Delta(a,r)$ as $|a|\to1^-$. Hence
\[
 0\le\frac1{A(\Delta(a,r))}\int_{\Delta(a,r)}
 \frac{\mathcal F_q^{\varphi,\psi}(w)}{\log(1/|w|)}\,dA(w)
 \le\sup_{w\in\Delta(a,r)}
 \frac{\mathcal F_q^{\varphi,\psi}(w)}{\log(1/|w|)}
 \longrightarrow0\qquad(|a|\to1^-).
\]
Compactness now follows from Theorem~\ref{thm:averaged-counting}.

Conversely, suppose that $C_\varphi-C_\psi$ is compact and that both
symbols have bounded valence. By compactness on $H^2$ and
\cite[Remark~4.9]{GNS2026}, we have
$\mathcal F_2(w)/\log(1/|w|)\to0$ as $|w|\to1^-$.
For $q\ge2$, use $\mathcal F_q\le\mathcal F_2$. For $0<q<2$,
H\"older's inequality in \eqref{eq:paired-counting-definition} gives
\[
 \frac{\mathcal F_q(w)}{\log(1/|w|)}
 \le
 \left(\frac{\mathcal F_2(w)}{\log(1/|w|)}\right)^{q/2}
 \left(\frac{\mathcal F_0(w)}{\log(1/|w|)}\right)^{1-q/2}.
\]
The last ratio is bounded near $\T$ by Littlewood's inequality
$N_\chi(w)\le\log(1/|\sigma_{\chi(0)}(w)|)
\lesssim_\chi\log(1/|w|)$ for $\chi=\varphi,\psi$.
Thus the limit is zero for every $q>0$.
\end{proof}

The Hilbert--Schmidt example in \cite[Theorem~1.3]{GNS2026}
has a positive boundary limsup of $\mathcal F_2(w)/\log(1/|w|)$.

\section{Counterexamples to a pointwise counting condition}
\label{sec:examples}

For a constant symbol $c\in\D$, the operator $C_cf=f(c)1$
has rank one. Thus $C_\varphi-C_c$ is compact if and only if
$C_\varphi$ is compact, and their essential norms agree for $p\ge1$.
By \cite[Theorem~1.1]{LuoLi2011},
\[
 \norm{C_\varphi-C_c}_{e,H^p}^p
 \asymp_p\limsup_{|w|\to1^-}\frac{N_\varphi(w)}{\log(1/|w|)},
 \qquad 1<p<\infty.
\]
For $p=2$, equality holds by \cite[Theorem~2.3]{Shapiro1987}.

We asked in \cite[Remark~3.3]{ShiLi2018} whether compactness
of $C_\varphi-C_\psi$ is equivalent to
\begin{equation}
 \lim_{|w|\to1^-}\rho(w)\frac{N_\varphi(w)+N_\psi(w)}{\log(1/|w|)}
 =0.
 \label{poly:target-test}
\end{equation}
Here $\rho(w)=d(\varphi(w),\psi(w))$ is evaluated at $w$.
In \eqref{eq:paired-counting-definition}, the weight $\rho(z)^q$
is evaluated at each preimage $z$.
Two pairs of univalent polynomial symbols show that
\eqref{poly:target-test} is neither necessary nor sufficient for
compactness.

\begin{proposition}
\label{poly:target-condition}
For the pairs below, put
$\rho_j(z)=d(\varphi_j(z),\psi_j(z))$ for $j=1,2$.
\begin{enumerate}[label=\textup{(\roman*)},itemsep=3pt]
\item Let
\[
 \varphi_1(z)=-\frac{1+z}{2},
 \qquad
 \psi_1(z)=-\left(\frac{1+z}{2}+\frac{(1-z)^3}{32}\right).
\]
Both are univalent self-maps of $\D$, and
$C_{\varphi_1}-C_{\psi_1}$ is compact on every
$H^p$, $0<p<\infty$, whereas
\[
 \lim_{r\to1^-}\rho_1(-r)
 \frac{N_{\varphi_1}(-r)+N_{\psi_1}(-r)}{\log(1/r)}=1.
\]
\item Let $\varphi_2(z)=(1-z)/2$ and
$\psi_2(z)=\varphi_2(z)^2$.
Both are univalent self-maps of $\D$, and
\[
 \lim_{|w|\to1^-}\rho_2(w)
 \frac{N_{\varphi_2}(w)+N_{\psi_2}(w)}{\log(1/|w|)}=0,
\]
whereas $C_{\varphi_2}-C_{\psi_2}$ is noncompact
on every $H^p$, $0<p<\infty$.
\end{enumerate}
\end{proposition}

\begin{proof}
For \textup{(i)}, we first verify that $\varphi_1$ and $\psi_1$
are univalent self-maps. Put $h=|1-z|$ and $x=1-|z|^2$.
On $\T$, we have
\[
 |\varphi_1(z)|\le1-\frac{h^2}{8},\qquad
 |\psi_1(z)|\le1-\frac{h^2}{8}+\frac{h^3}{32}
 \le1-\frac{h^2}{16}.
\]
By the maximum modulus principle, both are self-maps of $\D$.
The only boundary contact point of either symbol is $1$, and
$\varphi_1(1)=\psi_1(1)=-1$. The affine map $\varphi_1$ is univalent,
and $\operatorname{Re}(-\psi_1)'(z)
=\operatorname{Re}(1/2-3(1-z)^2/32)>1/8$ on $\D$.
For distinct $z_1,z_2\in\D$, integration along the segment joining
them gives
\[
 \operatorname{Re}
 \frac{(-\psi_1)(z_1)-(-\psi_1)(z_2)}{z_1-z_2}
 =\int_0^1\operatorname{Re}(-\psi_1)'(z_2+t(z_1-z_2))\,dt>\frac18.
\]
Thus $\psi_1$ is univalent.

To prove compactness, we estimate the product of $\rho_1(z)$ and
the boundary ratios $x/(1-|\chi(z)|^2)$ for $\chi=\varphi_1,\psi_1$.
Using $|1+z|^2+|1-z|^2=2(1+|z|^2)$, we obtain
$1-|\varphi_1(z)|^2=(2x+h^2)/4\ge(x+h^2)/4$.
Since $h\le2$ and $|\varphi_1(z)-\psi_1(z)|=h^3/32$,
\[
 \begin{aligned}
 1-|\psi_1(z)|
 &\ge 1-|\varphi_1(z)|-\frac{h^3}{32}\\
 &\ge \frac{x+h^2}{8}-\frac{h^3}{32}
 \ge\frac{x+h^2}{16}.
 \end{aligned}
\]
Consequently, $1-|\chi(z)|^2\ge(x+h^2)/16$ for
$\chi=\varphi_1,\psi_1$. The denominator in $\rho_1(z)$ satisfies
\[
 |1-\overline{\psi_1(z)}\varphi_1(z)|
 \ge 1-|\varphi_1(z)||\psi_1(z)|
 \ge \frac12\sum_{\chi=\varphi_1,\psi_1}(1-|\chi(z)|^2)
 \ge\frac{x+h^2}{16}.
\]
Thus $\rho_1(z)\le h^3/(2(x+h^2))$, and
\[
 \rho_1(z)\sum_{\chi=\varphi_1,\psi_1}
 \frac{x}{1-|\chi(z)|^2}
 \le\frac{16xh^3}{(x+h^2)^2}
 \le8\sqrt{x}.
\]
The last inequality follows from
$x+h^2\ge2h\sqrt{x}$ and $x+h^2\ge h^2$.
Since $\varphi_1$ and $\psi_1$ are univalent and
$x=1-|z|^2\to0$ as $|z|\to1^-$, compactness on $H^p$ for
$0<p<\infty$ follows from \cite[Corollary~4.2]{DoubtsovRutsky2025}.

We compute the limit in \textup{(i)} along $w=-r$.
As $r\to1^-$, $\varphi_1(-r)\to0$ and $\psi_1(-r)\to-1/4$,
so $\rho_1(-r)\to1/4$. For $r$ sufficiently close to $1$, the
preimages of $-r$ under $\varphi_1$ and $\psi_1$ are $2r-1$ and
$t_r\in(0,1)$, respectively. Indeed, $-\psi_1$ is real and strictly
increasing on $[0,1]$, with $-\psi_1(1)=1$. The equation
$\psi_1(t_r)=-r$ gives $1-r=(1-t_r)/2-(1-t_r)^3/32$,
so $t_r\to1$ and $1-t_r\sim2(1-r)$ as $r\to1^-$. By univalence,
$N_{\varphi_1}(-r)=\log(1/(2r-1))$ and
$N_{\psi_1}(-r)=\log(1/t_r)$. Both counting functions divided by
$\log(1/r)$ therefore tend to $2$. Multiplying their sum by
$\rho_1(-r)$ gives the limit $1$ in \textup{(i)}.

For \textup{(ii)}, we first show that the image closures of both
symbols meet $\T$ only at $1$. Write $u(z)=(1-z)/2$, so $\varphi_2=u$ and
$\psi_2=u^2$. Since $u$ is univalent and $\operatorname{Re}u>0$
on $\D$, equality $u(z_1)^2=u(z_2)^2$ forces $u(z_1)=u(z_2)$.
Thus $\psi_2$ is also univalent. For $z\in\overline\D$,
$|u(z)|\le1$ with equality only at $z=-1$, where $u(-1)=1$.
Hence $\overline{\varphi_2(\D)}\cap\T
=\overline{\psi_2(\D)}\cap\T=\{1\}$.

To prove \eqref{poly:target-test}, we estimate the ratio near $w=1$.
For $\chi=\varphi_2,\psi_2$, the Schwarz--Pick
lemma and univalence give
\[
 N_\chi(w)\le
 \log\frac1{|\sigma_{\chi(0)}(w)|}
 \lesssim_\chi\log\frac1{|w|},
 \qquad |w|\to1^-.
\]
As $w\to1$, we have $u(w)=(1-w)/2\to0$ and
\[
 \rho_2(w)=\frac{|u(w)(1-u(w))|}{|1-\overline{u(w)}u(w)^2|}
 \sim\frac{|1-w|}{2}.
\]
The ratio in \eqref{poly:target-test} is therefore bounded by a
constant times $\rho_2(w)$ as $w\to1$.
If at least one counting function is nonzero at each point of a
sequence $(w_j)$ with $|w_j|\to1^-$, every cluster point of $(w_j)$
lies in $\{1\}$. Thus $w_j\to1$, and \eqref{poly:target-test} holds.

To show noncompactness, take $z=-r$ with $r\to1^-$ and put
$u_r=u(-r)=(1+r)/2$. As $r\to1^-$,
$\rho_2(-r)=u_r/(1+u_r+u_r^2)\to1/3$. Since
$1-r^2=4u_r(1-u_r)$, we also have
\[
 \frac{1-r^2}{1-u_r^2}
 =\frac{4u_r}{1+u_r}\to2,
 \qquad
 \frac{1-r^2}{1-u_r^4}
 =\frac{4u_r}{(1+u_r)(1+u_r^2)}\to1.
\]
Consequently,
\[
 \rho_2(-r)\left(
 \frac{1-r^2}{1-u_r^2}
 +\frac{1-r^2}{1-u_r^4}\right)\to1.
\]
\cite[Corollary~4.2]{DoubtsovRutsky2025} shows that
$C_{\varphi_2}-C_{\psi_2}$ is noncompact on $H^p$ for every
$0<p<\infty$.
\end{proof}

\noindent\textbf{Use of Generative-AI tools declaration.} The authors used artificial intelligence tools for language editing, LATEX formatting, and limited assistance with individual mathematical arguments. The overall proof strategy and mathematical development are the authors’ own. All mathematical content was independently reviewed and verified by the authors, who take full responsibility for the final manuscript.

\noindent\textbf{Data Availability.} Data sharing is not applicable to this article, as no datasets were generated or analyzed during the current study.

\bigskip

\noindent\textbf{Conflict of interest.} The authors declare no competing interests.

\end{document}